\documentclass[11pt,reqno]{amsart}
\usepackage[T1]{fontenc}
\usepackage{lmodern}
\usepackage[expansion=false]{microtype}
\usepackage[a4paper,hmargin=28mm,vmargin=26mm]{geometry}
\usepackage{amsmath,amssymb,amsthm,mathtools,mathrsfs}
\usepackage{enumitem}
\usepackage{hyperref}
\hypersetup{hidelinks,pdftitle={Krylov estimates for kinetic pure-jump Ito processes}}
\usepackage{xcolor}
\newif\ifshowrevisions
\showrevisionstrue
\definecolor{revisionblue}{RGB}{0,58,186}
\newcommand{\revisioncolor}{\ifshowrevisions\color{revisionblue}\else\color{black}\fi}

\newcommand{\revred}[1]{\ifshowrevisions\textcolor{red}{#1}\else#1\fi}
\makeatletter
\newcommand{\revredtag}{%
  \ifshowrevisions
    \let\savedtagform\tagform@
    \def\tagform@##1{\savedtagform{\revred{##1}}}%
  \fi}
\makeatother
\numberwithin{equation}{section}
\newtheorem{theorem}{Theorem}[section]
\newtheorem{lemma}[theorem]{Lemma}
\newtheorem{definition}[theorem]{Definition}
\newtheorem{corollary}[theorem]{Corollary}
\newtheorem{assumption}[theorem]{Assumption}

\theoremstyle{remark}
\newtheorem{remark}[theorem]{Remark}
\newcommand{\R}{\mathbb R}
\newcommand{\E}{\mathbb E}
\newcommand{\PP}{\mathbb P}

\newcommand{\dd}{\mathrm d}
\def\<{{\langle}}
\def\1{{\mathbf 1}}
\def\q{{q}}
\def\eps{{\epsilon}}
\def\bx{{\mathbf x}}
\def\by{{\mathbf y}}
\def\mf{{\boldsymbol f}}
\def\e{{\rm e}}
\def\p{{\partial}}
\def\>{{\rangle}}
\newcommand{\Av}{\mathcal A_v}
\newcommand{\dv}{\partial_v}
\newcommand{\norm}[1]{\left\lVert#1\right\rVert}
\newcommand{\ind}{\mathbf 1}
\newcommand{\Law}{\operatorname{Law}}

\allowdisplaybreaks[2]
\setlist[enumerate]{leftmargin=*,itemsep=3pt}
\title[Krylov estimates for kinetic pure-jump It\^o processes]{Krylov estimates for kinetic pure-jump It\^o processes}

\author{Zimo Hao and Xicheng Zhang}

\address{Zimo Hao: School of Mathematics and Statistics, Beijing Institute of Technology, Beijing 100081, China,
Email: zmhao@bit.edu.cn}

\address{Xicheng Zhang:
School of Mathematics and Statistics, Beijing Institute of Technology, Beijing 100081, China\\
Faculty of Computational Mathematics and Cybernetics, Shenzhen MSU-BIT University, 518172 Shenzhen, China\\
Email: xczhang.math@bit.edu.cn
 }

\date{\today}

\subjclass[2020]{60H10, 60G52, 35R09}
\keywords{Krylov estimate, kinetic process, occupation measure, ABP estimates}

\begin{document}
\begin{abstract}
For any $\alpha\in(0,2)$, we prove space-time Krylov estimates for
kinetic pure-jump It\^o processes with a symmetric $\alpha$-stable
reference measure, where the spectral measure is nondegenerate but may be
singular, and the predictable jump intensity is even in the jump increment
and bounded above and below by positive constants. Under a weighted
integral condition near the origin, we allow measurable dependence
on the direction of the jump.
As applications, we show the weak existence of solutions to the
kinetic SDEs with measurable coefficients and obtain
an ABP-type maximum estimate for nonlocal kinetic equations.
\end{abstract}
\maketitle

\section{Introduction and main result}\label{sec:intro}

Let $\mathfrak F=(\Omega,\mathcal F,(\mathcal F_t)_{t\geqslant0},\PP)$
be a filtered probability space satisfying the usual conditions, and
let $W$ be a standard $\R^d$-valued Brownian motion with respect to
$(\mathcal F_t)$. Denote by $\mathcal S^d$ the set of symmetric
positive definite $d\times d$ matrices. Consider the It\^o process
\[
 \mathsf X_t=\mathsf X_0+\int_0^t b_s\dd s+\int_0^t\sqrt{2a_s}\dd W_s,
\]
where $\mathsf X_0$ is $\mathcal F_0$-measurable and $(b,a)$ is a
progressively measurable process with values in $\R^d\times\mathcal S^d$.
Suppose that for some $M_b>0$ and $0<\lambda\leqslant\Lambda<\infty$,
\begin{align}\label{Con1}
|b_s(\omega)|\leqslant M_b,\ \ \lambda I_d\preceq a_s(\omega)\preceq \Lambda I_d.
\end{align}
By the classical Krylov estimate~\cite[Section~2.3]{Krylov}, for any $T>0$ there is
a constant $C=C(T,d,\lambda,\Lambda,M_b)>0$ such that for every
Borel function $f\in L^{d+1}((0,T)\times\R^d)$,
\begin{equation}\label{Kr1}
 \E\left[\int_0^T |f(s,\mathsf X_s)|\dd s\right]
 \leqslant C\|f\|_{L^{d+1}((0,T)\times\R^d)}.
\end{equation}

To see the connection between \eqref{Kr1} and the parabolic
Aleksandrov--Bakelman--Pucci (ABP) estimate, consider the Bellman
equation
\begin{equation}\label{eq:eigen}
 \p_tu+\mathcal P_{\lambda,\Lambda}(\nabla^2u)+M_b|\nabla u|+f=0
 \quad\mbox{in }(0,T)\times\R^d,\qquad u(T,\cdot)=0,
\end{equation}
where $\mathcal P_{\lambda,\Lambda}(A)$ is the maximal Pucci operator, 
defined for a symmetric $d\times d$ matrix $A$ by
$$
\mathcal P_{\lambda,\Lambda}(A):=
\sup_{\lambda I_d\preceq Q\preceq\Lambda I_d}\operatorname{tr}(QA).
$$
For $f\in C_c^\infty((0,T)\times\R^d)$,
by the dynamic programming principle and the viscosity
characterization of the value function (see \cite[Chapters IV and V]{FS}),
we have
\[
 u(t,x)=\sup_{(b,a)}\E_{t,x}\left[\int_t^T f(s,\mathsf X_s)\dd s\right],
\]
where the supremum is taken over all admissible control $(b,a)$ satisfying \eqref{Con1} and $\E_{t,x}$ refers to the process started from $\mathsf X_t=x$. Applying \eqref{Kr1} on $[t,T]$ uniformly in the initial
point and the controls, we obtain
\begin{equation}\label{ABP1}
 \|u\|_{L^\infty([0,T]\times\R^d)}
 \leqslant C\|f\|_{L^{d+1}((0,T)\times\R^d)}.
\end{equation}

\vspace{2mm}

Let us now consider the kinetic It\^o process
\[
 \mathsf X_t=\mathsf X_0+\int_0^t\mathsf V_s\dd s,\qquad
 \mathsf V_t=\mathsf V_0+\int_0^t b_s\dd s+\int_0^t\sqrt{2a_s}\dd W_s,
\]
where $(\mathsf X_0,\mathsf V_0)$ is $\mathcal F_0$-measurable and $(b,a)$ satisfies \eqref{Con1}.
Such processes are widely used in kinetic models such as the Vlasov--Poisson--Fokker--Planck equation and Landau equations.
The kinetic setting is substantially more delicate than the nondegenerate diffusion case.
First, at the level of the SDE, the Brownian noise acts only on the velocity component,
so that the process itself is degenerate. Correspondingly, the associated parabolic
operator is not uniformly elliptic in the full $(x,v)$ variables. Thus the diffusion regularizes
only the velocity variable directly. Regularization in the position variable
arises through transport. Second, even in the constant coefficient case,
the kinetic semigroup involves the transport of position by velocity.
For instance, the semigroup
$$
P_tf(x,v):=\mathbb E f\left(x+tv+\int_0^t W_s \dd s, v+W_t\right)
$$
does not
commute with differentiation in $v$. Indeed, for $f\in C_b^1(\R^{2d})$,
$$
\nabla_v P_t f=P_t(\nabla_v f+t\nabla_x f),
$$
so that velocity differentiation generates an additional position derivative. Third,
from a geometric point of view, the classical ABP argument relies on contact sets and
the associated normal mapping to obtain full-dimensional volume control. In the kinetic
setting, the lack of uniform ellipticity in the $x$-direction prevents a direct
application of this argument, and the contact geometry must be adapted to the
degenerate transport structure.

\vspace{2mm}

In a recent work \cite{HZ26}, we establish the following Krylov estimate.
For any $T>0$, there are a sufficiently large
$p=p(\lambda,\Lambda,d,M_b)>1$ and a constant
$C=C(T,\lambda,\Lambda,d,M_b)>0$ such that
for all nonnegative $f\in L^p((0,T)\times\R^d\times\R^d)$,
\begin{equation}\label{Kr2}
 \E\left[\int_0^T f(s,\mathsf X_s,\mathsf V_s)\dd s\right]
 \leqslant C\|f\|_{L^p((0,T)\times\R^d\times\R^d)}.
\end{equation}
Using this estimate, we establish a Harnack inequality for
nondivergence kinetic equations with measurable coefficients.
Let us briefly recall the argument. By Girsanov's theorem, we may remove $b$ since
$(2a_s)^{-1/2}b_s$ is bounded. Under the resulting measure, set
\[
 \mathsf Z_t:=(\mathsf X_t-t\mathsf V_t,\mathsf V_t),\quad
 \mu_t:=\Law(\mathsf Z_t),\quad
 \mathfrak a_t(y,v):=\E[a_t\mid\mathsf Z_t=(y,v)].
\]
By It\^o's formula, $\mu_t$ solves the following Fokker--Planck
equation in the distributional sense,
\[
 \p_t\mu_t=\sum_{i,j=1}^d(\p_{v_i}-t\p_{y_i})(\p_{v_j}-t\p_{y_j})
                          (\mathfrak a^{ij}_t\mu_t).
\]
To establish the Krylov estimate for $\mathsf Z_t$, we mollify
$\mu_t$ by a Gaussian kernel associated with the kinetic equation.
Related ABP estimates for second-order kinetic equations in
nondivergence form with measurable uniformly elliptic diffusion matrix $A=A(t,v)$ were obtained by 
Loher, Mooney and Mouhot~\cite[Theorem~1.1]{LMM} for every $p>2d+1$. 
When $A=A(t,x,v)$, by a purely analytic method, Loher et al. in \cite[Theorem~1.1]{LMMNSZ} showed that the ABP
estimate holds for some $p>1$ depending only on the dimension and the ellipticity constants.

\vspace{2mm}

In this paper, we aim to extend the method of \cite{HZ26} to kinetic processes driven by $\alpha$-stable-like processes, 
$0<\alpha<2$, which are pure jump processes.  
Even in the absence of the transport term, the form
of the ABP estimate depends on the jump kernel. For nonlocal elliptic
equations, the estimate of Caffarelli and Silvestre~\cite{CS}
involves a covering of the contact set. For a class of kernels
of the form $h^\top A(x)h/|h|^{d+\alpha+2}$ in dimension $d\geqslant2$,
Guillen and Schwab~\cite[Theorem~1.3]{GS} obtained a bound involving
both the $L^\infty$ and $L^d$ norms of the source on the contact set
of a suitable envelope. For related classes of kernels,
Kitano~\cite{Ki20,Ki22} obtained bounds in terms of the $L^p$ norm
alone for a range of exponents. In the parabolic case,
Chang Lara and D\'avila~\cite{CD} proved a partial ABP estimate.
For the fractional heat equation
on bounded regular domains, Biswas and L\H{o}rinczi~\cite[Theorem~3.2]{BL}
obtained a space-time $L^p$ estimate for $p>1+d/\alpha$.

\vspace{2mm}

In the kinetic setting, Hao, Peng and Zhang~\cite[Section~7]{HPZ}
constructed fundamental solutions under smoothness and decay
assumptions. Chen and Zhang~\cite{CZ} proved maximal $L^p$ regularity
for time-dependent jump measures which may be singular but are
independent of $(x,v)$. For $1<\alpha<2$, Marino and Menozzi~\cite{MM}
obtained Krylov estimates for a class of degenerate L\'evy-driven
SDEs with spatially H\"older continuous coefficients.
Marino~\cite{Marino} proved Schauder estimates for degenerate
Kolmogorov equations with a fixed symmetric stable operator and
anisotropically H\"older continuous drifts. His results also cover
the case $\alpha=1$.
For nonlocal kinetic equations in divergence form,
Loher~\cite[Section~6, Theorem~14]{Lo} proved a Nash upper bound
assuming the existence of a fundamental solution with the properties
specified there. Auscher and Niebel~\cite{AN} constructed the
fundamental solution for measurable kernels $K(t,x,v,w)$ comparable
to $|v-w|^{-d-\alpha}$ and symmetric in $v,w$, in particular, which produces the ABP estimates for any
$p>1+d+2d/\alpha$ (see \cite[Theorems~1.1, 2.4 and~3.6]{AN}).
The symmetry $K(v,w)=K(w,v)$ leads to a symmetric bilinear form in the velocity variable. In the
nondivergence case considered here, we assume that the jump intensity
is even in the increment $h$. When the jump measure has a density,
this reads $K(v,v+h)=K(v,v-h)$ (see Loher~\cite[Section~1.6, (17)--(18)]{Lo}).
This gives a second order difference at each fixed $v$, but in general
the energy argument based on interchanging $v$ and $w$ no longer
applies. Following \cite{HZ26}, we estimate the occupation measure
directly. This allows us to treat predictable
jump intensities and singular spectral measures under a weighted
integral condition on the intensity near the origin.

\vspace{2mm}

We now state our assumptions. For the rest of the paper,
we write $\R_+=[0,\infty)$ and let $B_r$ denote the
open ball of radius $r$ centred at the origin. Fix $d\geqslant1$
and $0<\alpha<2$.
Let $\Sigma$ be a finite symmetric Borel measure on the unit sphere
$\mathbb S^{d-1}$.
Define the L\'evy measure $\nu$ by
\begin{equation}\label{main:nu}
 \nu(A)=\int_0^\infty\!\!\!\int_{\mathbb S^{d-1}}
       \ind_A(r\theta)\Sigma(\dd\theta)\frac{\dd r}{r^{1+\alpha}}.
\end{equation}
We assume that $\Sigma$ is nondegenerate in the sense that
\begin{equation}\label{main:spectral}
\int_{\mathbb S^{d-1}}
|e\cdot\theta|^2\Sigma(\dd\theta)>0,\ \ \forall e\in\mathbb S^{d-1}.
\end{equation}
Let $N(\dd t,\dd h,\dd\zeta)$ be a Poisson random measure on
$\R_+\times\R^d\times\R_+$ with $(\mathcal F_t)$-compensator
$\dd t\,\nu(\dd h)\dd\zeta$. Write
\[
\widetilde N(\dd t,\dd h,\dd\zeta)
 =N(\dd t,\dd h,\dd\zeta)-\dd t\,\nu(\dd h)\dd\zeta.
\]
Let $(\omega,t,h)\mapsto\kappa_t(\omega,h)$ be
$\mathcal P_{\rm pred}\otimes\mathcal B(\R^d\setminus\{0\})$-measurable, where
$\mathcal P_{\rm pred}$ is the predictable $\sigma$-algebra.
Fix $0<\lambda\leqslant\Lambda<\infty$. We assume
\begin{equation}\label{main:intensity}
 \lambda\leqslant\kappa_t(\omega,h)\leqslant\Lambda,\quad
 \kappa_t(\omega,h)=\kappa_t(\omega,-h).
\end{equation}
Let $(\mathsf X_0,\mathsf V_0)$ be $\mathcal F_0$-measurable and
let $b$ be an $\R^d$-valued progressively measurable process.
Consider the kinetic pure-jump It\^o process
\begin{equation}\label{main:sde}
\left\{
\begin{aligned}
 \mathsf X_t&=\mathsf X_0+\int_0^t\mathsf V_s\dd s,\\
 \mathsf V_t&=\mathsf V_0+\1_{\alpha\in[1,2)}\int^t_0b_s\dd s+
 \int_0^t\!\!\int_{\R^d}\!\!\int_{\R_+}
   \ind_{(0,\kappa_s(h)]}(\zeta)h\,
                    \widetilde N(\dd s,\dd h,\dd\zeta).
\end{aligned}
\right.
\end{equation}
Here and below, the jump integral over $\R^d$ is understood as the
sum of the integral with respect to $\widetilde N$ on $B_1$ and
that with respect to $N$ on $B_1^c$. This agrees with symmetric
truncation since, by the symmetry of $\nu$ and \eqref{main:intensity},
the compensating drift vanishes on every annulus $0<r<|h|<R<\infty$.
We omit the origin in integrals with respect to $\nu$ and write
$\widehat h:=h/|h|$ for $h\ne0$ and $M_\Sigma:=\Sigma(\mathbb S^{d-1})$.

\begin{assumption}\label{main:weighted}
Suppose that for some $M_b>0$, $|b_t|\leqslant M_b$ for
$\dd t\otimes\PP$-almost every $(t,\omega)$. Suppose also that there exist
$\beta\in(0,\alpha)$, a constant $M_\kappa<\infty$ and a
$\mathcal P_{\rm pred}\otimes\mathcal B(\mathbb S^{d-1})$-measurable
random field $c_t(\omega,\theta)$ with values in $[\lambda,\Lambda]$
such that for Lebesgue almost every $t\geqslant0$,
\begin{equation}\label{main:weighted-bound}
 \int_{B_1\setminus\{0\}} |h|^{\alpha-\beta}
        \E\left|\kappa_t(h)-c_t(\widehat h)\right|
                  \nu(\dd h)\leqslant M_\kappa.
\end{equation}
\end{assumption}

\begin{remark}\label{rem:weighted-holder}
Condition \eqref{main:weighted-bound} concerns the radial behaviour
of $\kappa_t$ near the origin. Indeed, by \eqref{main:nu}, its
left-hand side equals
\[
 \int_0^1\!\!\int_{\mathbb S^{d-1}}\E|\kappa_t(r\theta)-c_t(\theta)|
                 \,\Sigma(\dd\theta)\frac{\dd r}{r^{1+\beta}}.
\]
Since $\int_0^1r^{-1-\beta}\dd r=\infty$, the triangle inequality
shows that $c$ is unique up to a $\dd t\otimes\PP\otimes\Sigma$-null
set. By symmetry we may replace $c_t(\theta)$ by
$(c_t(\theta)+c_t(-\theta))/2$ without increasing $M_\kappa$.
No continuity in $\theta$ is required. In particular, if
$\kappa_t(h)=c_t(\widehat h)$, we may take $M_\kappa=0$.
\end{remark}

\newtheorem{example}{Example}
\begingroup

We illustrate this assumption by  the following two examples.

\begin{example}\label{ex:holder-jumps}
Suppose that for some $\delta\in(0,1]$ and $C>0$, for almost every $t$ and all $\theta\in\mathbb S^{d-1}$,
\[
\E |\kappa_t(r\theta)-\kappa_t(r'\theta)|\leqslant C|r-r'|^\delta,\ r,r'\in(0,1).
\]
Then for each such $t$ and each $\theta$, we have
\[
 \sum_{n=1}^\infty\E|\kappa_t(2^{-n}\theta)-\kappa_t(2^{-n-1}\theta)|
 \leqslant C\sum_{n=1}^\infty 2^{-(n+1)\delta}<\infty.
\]
Thus $\kappa_t(2^{-n}\theta)$ converges almost surely. Taking
$c_t(\omega,\theta):=\limsup_{n\to\infty}\kappa_t(\omega,2^{-n}\theta)$,
we obtain a $\mathcal P_{\rm pred}\otimes\mathcal B(\mathbb S^{d-1})$-measurable
random field. By Fatou's lemma,
$\E|\kappa_t(r\theta)-c_t(\theta)|\leqslant Cr^\delta$.
Hence, for each $0<\beta<\delta\wedge\alpha$,
\[
 \int_{B_1}|h|^{\alpha-\beta}\E|\kappa_t(h)-c_t(\widehat h)|\nu(\dd h)
 \leqslant CM_\Sigma\int_0^1 r^{\delta-\beta-1}\dd r
 =\frac{CM_\Sigma}{\delta-\beta}.
\]
\end{example}

\begin{example}\label{ex:stable-kinetic}
Let $L$ be a symmetric $\alpha$-stable $(\mathcal F_t)$-L\'evy process
with L\'evy measure $\nu$ as in \eqref{main:nu}. Let $\sigma$ be a
predictable $\mathcal S^d$-valued process satisfying
$K^{-1}I_d\preceq\sigma_s\preceq K I_d$ for some $K\geqslant1$.
With $b$ as in Assumption~\ref{main:weighted}, consider
\[
 \mathsf X_t=\mathsf X_0+\int_0^t\mathsf V_s\,\dd s,\quad
 \mathsf V_t=\mathsf V_0+\1_{\alpha\in[1,2)}\int_0^t b_s\,\dd s
                  +\int_0^t\sigma_s\,\dd L_s.
\]
Since $\Delta\mathsf V_s=\sigma_s\Delta L_s$, the jump measure of
$\mathsf V$ has compensator $\dd s\,\nu_s^\sigma(\dd h)$, where
$\nu_s^\sigma(B)=\nu(\sigma_s^{-1}B)$. By \eqref{main:nu}, its spectral measure is given by
\[
 \Sigma_s^\sigma(A)=\int_{\mathbb S^{d-1}}
 \ind_A(\widehat{\sigma_s\theta})\,|\sigma_s\theta|^\alpha\Sigma(\dd\theta).
\]
Suppose that $\lambda\Sigma\leqslant\Sigma_s^\sigma\leqslant\Lambda\Sigma$
for $\dd s\otimes\PP$-almost every $(s,\omega)$. By symmetry and the
Radon--Nikodym theorem on $\mathcal P_{\rm pred}\otimes\mathcal B(\mathbb S^{d-1})$,
we may choose an even predictable density
$c_s=\dd\Sigma_s^\sigma/\dd\Sigma$ with values in $[\lambda,\Lambda]$.
Then $\nu_s^\sigma(\dd h)=c_s(\widehat h)\nu(\dd h)$, so
$\kappa_s(h):=c_s(\widehat h)$ satisfies \eqref{main:intensity} and
\eqref{main:weighted-bound} with $M_\kappa=0$ for every $\beta\in(0,\alpha)$.

If $L$ is rotationally invariant, that is, $\Sigma(\dd\theta)=\dd\theta$ is the uniform distribution, then
\[
 c_s(\theta)=|\sigma_s^{-1}\theta|^{-d-\alpha}/\det(\sigma_s),
 \quad K^{-2d-\alpha}\leqslant c_s(\theta)\leqslant K^{2d+\alpha}.
\]
For arbitrary $\Sigma$, if $\sigma_s=a_s I_d$, then $c_s=a_s^\alpha$
by homogeneity. In general, the bounds on $\sigma_s$ alone do not
ensure comparability. Indeed, if $d=2$, $\Sigma$ is supported on
$\{\pm e_1,\pm e_2\}$ and
$\sigma_s=\left(\begin{smallmatrix}2&1\\1&2\end{smallmatrix}\right)$,
then $\Sigma_s^\sigma$ and $\Sigma$ have disjoint supports.

Under the above comparability condition, the jump representation in
\eqref{main:sde} follows on an extension of the probability space
from Ikeda and Watanabe~\cite[Chapter~II, Theorem~7.4]{IW}, with
characteristic measure $\nu(\dd h)\dd\zeta$ and predictable map
$(h,\zeta)\mapsto h\ind_{(0,\kappa_s(h)]}(\zeta)$.
\end{example}
\endgroup

We can now state our main result. For simplicity, write
\[
 \Theta:=(\alpha,d,\lambda,\Lambda,M_b,M_\kappa,\beta,\Sigma).
\]
\begin{theorem}\label{main:krylov}
Let $(\mathsf X,\mathsf V)$ be given by \eqref{main:sde}. Under
\eqref{main:nu}--\eqref{main:intensity} and Assumption~\ref{main:weighted},
there exists $q=q(\Theta)\in(0,1/3)$ such that, with $p:=(1+q)/q$,
for any $T>0$ and every nonnegative Borel function
$f:\R_+\times\R^{2d}\to\R$,
\begin{equation}\label{main:Krylov}
 \E\left[\int_0^Tf(t,\mathsf X_t,\mathsf V_t)\dd t\right]
 \leqslant C_{T,p,\Theta}\|f\|_{L^p((0,T)\times\R^{2d})}.
\end{equation}
In particular, for Lebesgue almost every $t>0$, the law of
$(\mathsf X_t,\mathsf V_t)$ has a density $\rho_t$ satisfying
\begin{equation}\label{main:density}
 \int_0^T\!\!\!\int_{\R^{2d}}\rho_t(z)^{1+q}\dd z\dd t  \leqslant C_{T,p,\Theta},\ \ T>0.
\end{equation}
\end{theorem}

We emphasize that \eqref{main:Krylov} holds in the critical case
$\alpha=1$ without any smallness assumption on $M_b$. Under
the kinetic scaling $(t,x,v)\mapsto(rt,r^2x,rv)$ the velocity drift
and the stable operator have the same order, so the bound on the
drift does not decrease as $r\downarrow0$.
In the nondegenerate setting, Chaudru de Raynal, Menozzi and
Priola~\cite{CdRMP} proved weak well-posedness for SDEs with
additive symmetric $1$-stable noise
and bounded continuous drift. For nondegenerate stable-like SDEs
with spatially H\"older continuous jump intensities, Song and
Xie~\cite[Lemma~5.4]{SX} obtained a Krylov estimate for bounded
measurable drifts of sufficiently small $L^\infty$ norm.
Theorem~\ref{main:krylov} allows an arbitrary bounded progressively
measurable drift in the velocity equation, even when $\Sigma$ is
supported on the coordinate axes. 

\begin{remark}\label{rem:weighted-counterexample}
For measurable coefficients satisfying \eqref{Con4} and \eqref{Con5},
the Krylov estimate \eqref{main:Krylov} yields an ABP-type estimate
for classical subsolutions with zero terminal data
(see Corollary~\ref{cor:abp}).
Without the weighted condition \eqref{main:weighted-bound}, however,
\eqref{main:Krylov} may fail for every $1\leqslant p<\infty$.
To see this, one can take the elliptic operator in the counterexample
of Jiang and Xu~\cite[Theorem~1.1]{JX} (see also \cite[Question~1.1]{GS})
as the generator of the velocity process and apply It\^o's formula
to their test functions up to the first exit of $\mathsf V$ from $B_1$.
It is therefore natural to ask how far one can weaken
\eqref{main:weighted-bound} while retaining \eqref{main:Krylov}.
\end{remark}

Let us briefly describe the proof of Theorem~\ref{main:krylov}.
As in \cite{HZ26}, the change of variables $(x,v)\mapsto(x-tv,v)$
removes the transport term. A velocity jump $h$ now becomes a jump
$\Gamma_th=(-th,h)$ in phase space. In Section~\ref{sec:Pre} we establish two-point
dissipation estimates and compare the jump directions at different
times. For each $\theta\in\mathbb S^{d-1}$, we decompose a jump along
$\Gamma_s\theta$ into $2d$ jumps along directions of the form
$\Gamma_{s+u}\omega$. Averaging over bases chosen according to
$\Sigma$ allows us to use the dissipation associated with the whole
spectral measure while keeping $\theta$ fixed in $c_s(\theta)$.
For $\alpha<1$ there is no drift in the velocity equation. For
$\alpha>1$ the drift contributes the locally integrable factor
$(t-s)^{-1/\alpha}$ in \eqref{en:weighted-remainder}. At $\alpha=1$
the same argument would give the nonintegrable factor $(t-s)^{-1}$.
In this case we use a one-dimensional Cauchy extension in
Lemma~\ref{crit:line} to control the drift by the dissipation.
The factor $\sqrt q$ in \eqref{sd218} allows us to absorb the drift
term by choosing $q$ sufficiently small in \eqref{en:q-choice}.
In a forthcoming paper~\cite{HZ27} we shall use Theorem~\ref{main:krylov}
to establish Krylov--Safonov estimates for nonlocal kinetic
equations in nondivergence form.

\vspace{2mm}

In Section~\ref{sec:Molli} we construct a stable smoothing kernel
adapted to the kinetic scaling and estimate its derivatives.
In Section~\ref{sec:marks} we use this kernel to mollify both the
law of the transformed process and the measures obtained by weighting
this law with the conditional expectations of the coefficients.
We then integrate the convex energy associated with $c_s(\theta)$
against $\Sigma(\dd\theta)$. Integration over a triangle in the
$(s,t)$-plane followed by passage to the diagonal yields
\eqref{main:Krylov}.

\vspace{2mm}

Finally, in Section~\ref{sec:SDE} we use the Krylov estimate to prove
the existence of weak solutions to kinetic SDEs driven by Poisson
random measures and to derive an ABP-type maximum estimate. When
$\kappa_t(z,h)=c_t(z,\widehat h)$, we may maximize over all even
Borel functions $c_t(z,\cdot)$ with values in $[\lambda,\Lambda]$.
The resulting nonlocal extremal operator $\mathcal M_\Sigma^+$ in
\eqref{eq:angular-extremal} plays the role of the maximal Pucci
operator in \eqref{eq:eigen}. Corollary~\ref{cor:abp-extremal} gives
the corresponding ABP-type estimate for classical subsolutions of
the fully nonlinear kinetic equation, even when $\Sigma$ is singular.

\vspace{2mm}

{\bf Notations:} Unless otherwise specified, we write
$\|\cdot\|_p$ for the $L^p$ norm in the spatial variables and omit
the domain of integration when it is the whole space. We write
$A\lesssim B$ if $A\leqslant CB$ for a constant $C$ independent of
the variables under consideration. 

\section{Preliminaries}\label{sec:Pre}

In this section we establish the dissipation estimates used in
Section~\ref{sec:marks}. We first consider the contribution of the
jump term. The following two-point inequality separates the
difference of the densities from that of the coefficients.
\begin{lemma}\label{lem:scalar}
Let $q\in(0,1)$ and $c_*>0$. Then for all $r_1,r_2>0$ and $c_1,c_2\geqslant c_*$,
\begin{align}\label{eq:scalar}
 (c_1r_1-c_2r_2)(r_1^q-r_2^q)
 \geqslant{}&\frac{c_*}{2}(r_1-r_2)(r_1^q-r_2^q)
 -\frac{q}{2c_*}(r_1\wedge r_2)^{1+q}(c_1-c_2)^2.
\end{align}
\end{lemma}
\begin{proof}
The case $r_1=r_2$ is immediate. By symmetry we may assume
$r_1>r_2$. Since
\[
 c_1r_1-c_2r_2=c_1(r_1-r_2)+(c_1-c_2)r_2
\]
and $c_1\geqslant c_*$, it suffices to estimate the contribution
of the second term. By Young's inequality,
\begin{align*}
 |c_1-c_2|r_2(r_1^\q-r_2^\q)
 &\leqslant \frac{c_*}{2}(r_1-r_2)(r_1^\q-r_2^\q)
  +\frac{(c_1-c_2)^2r_2^2}{2c_*}\frac{r_1^\q-r_2^\q}{r_1-r_2}\\
 &\leqslant \frac{c_*}{2}(r_1-r_2)(r_1^\q-r_2^\q)
  +\frac{\q}{2c_*}r_2^{1+\q}(c_1-c_2)^2,
\end{align*}
where the last inequality follows from the concavity of
$r\mapsto r^\q$. This proves \eqref{eq:scalar}.
\end{proof}

To control the last term in \eqref{eq:scalar}, we shall apply
the following convex function to pairs of the form $(r,cr)$.
For $\q\in(0,1)$ and $\bx=(x_1,x_2)\in(0,\infty)\times\R$, put
$r_\bx:=x_2/x_1$ and define
\begin{align}\label{En1}
 \Phi_\q(\bx):=x_1^{1+\q}+x_1^{\q-1}x_2^2
             =x_1^{1+\q}(1+r_\bx^2).
\end{align}
Then
\begin{align}\label{1214:02}
 \nabla\Phi_\q(\bx)=x_1^\q\big(1+\q+(\q-1)r_\bx^2,\,2r_\bx\big).
\end{align}
Here and below we set $r_{(0,0)}:=0$ and
$\Phi_\q(0,0)=0$, $\nabla\Phi_\q(0,0)=0$. These values of $\Phi_\q$
and $\nabla\Phi_\q$ agree with their limits as $\bx$ tends to the
origin with $|r_\bx|$ bounded. For $\bx,\by\in
((0,\infty)\times\R)\cup\{(0,0)\}$, let
\begin{align}\label{en:coercivity}
 \mathcal Q_\q(\bx,\by):=\<\nabla\Phi_\q(\bx)-\nabla\Phi_\q(\by),\bx-\by\>.
\end{align}
The next lemma shows that $\mathcal Q_\q$ controls both the
difference of the first components and that of the ratios.
\begin{lemma}\label{en:coercivity-lemma}
Let $0\leqslant\lambda\leqslant\Lambda$, $\Lambda>0$ and $\q\in(0,1/3)$.
Let $c_\Lambda:=1/[4(1\vee\Lambda^2)]$.
For all $\bx,\by\in(0,\infty)\times\R$ with
$|r_\bx|,|r_\by|\in[\lambda,\Lambda]$, we have
\begin{align}
 \mathcal Q_\q(\bx,\by)&\geqslant(1+\q)(x_1-y_1)(x_1^\q-y_1^\q),
          \label{en:mass}\\
 \mathcal Q_\q(\bx,\by)&\geqslant c_\Lambda(x_1\vee y_1)^{1+\q}
                   |r_\bx-r_\by|^2.\label{en:ratio}
\end{align}
Both \eqref{en:mass} and \eqref{en:ratio} hold also when one or both
points are the origin, with $r_{(0,0)}:=0$.
\end{lemma}
\begin{proof}
We first compute the Hessian for $x_1>0$ and $0<\q<1$. By
\eqref{1214:02}, we have
\begin{align}\label{Ma1}
\nabla^2\Phi_\q(\bx)=
\begin{pmatrix}
\q(1+\q)\,x_1^{\q-1}+(\q-1)(\q-2)x_1^{\q-3}x_2^2 &
2(\q-1)x_1^{\q-2}x_2\\[4pt]
2(\q-1)x_1^{\q-2}x_2 & 2x_1^{\q-1}
\end{pmatrix}.
\end{align}
Completing the squares, we obtain for $\mathbf v=(v_1,v_2)^\top$,
\begin{align}
 \mathbf v^\top\nabla^2\Phi_\q(\bx)\mathbf v
 &=\q(1+\q)x_1^{\q-1}v_1^2+\frac{x_1^{\q-1}}{1+\q}
 \Big[2(1-\q)(v_2-r_\bx v_1)^2+\q\big(2v_2-(1-\q)r_\bx v_1\big)^2\Big]\nonumber\\
 &\geqslant \q(1+\q)x_1^{\q-1}v_1^2
  +\frac{2(1-\q)}{1+\q}x_1^{\q-1}(v_2-r_\bx v_1)^2.\label{DZ1}
\end{align}
In particular, $\Phi_\q$ is convex for all $\q\in(0,1)$.

We now take $0<\q<1/3$. By symmetry we may assume $x_1\geqslant y_1>0$.
For $\bx_\theta:=\by+\theta(\bx-\by)$, we have
\[
 \mathcal Q_\q(\bx,\by)=\int_0^1(\bx-\by)^\top
      \nabla^2\Phi_\q(\bx_\theta)(\bx-\by)\dd\theta,
\]
and
\[
 x_2-y_2-r_{\bx_\theta}(x_1-y_1)
 =\frac{x_1y_1}{y_1+\theta(x_1-y_1)}(r_\bx-r_\by).
\]
Let $\tau=y_1/x_1\in(0,1]$. By \eqref{DZ1}, we obtain
\begin{align}
 \mathcal Q_\q(\bx,\by)
 &\geqslant \q(1+\q)(x_1-y_1)^2\int_0^1(y_1+\theta(x_1-y_1))^{\q-1}\dd\theta\nonumber\\
 &\quad+\frac{2(1-\q)}{1+\q}x_1^2y_1^2
   |r_\bx-r_\by|^2\int_0^1(y_1+\theta(x_1-y_1))^{\q-3}\dd\theta\nonumber\\
 &\geqslant (1+\q)(x_1-y_1)(x_1^\q-y_1^\q)
      +\tfrac12 x_1^{1+\q}\tau^\q|r_\bx-r_\by|^2,\label{DQ7}
\end{align}
where the last inequality follows from
\[
\frac{2(1-\q)}{1+\q}x_1y_1^{2-\q}\int_0^1
 (y_1+\theta(x_1-y_1))^{\q-3}\dd\theta
 =\frac{2(1-\q)}{(1+\q)(2-\q)}
 \frac{1-\tau^{2-\q}}{1-\tau}\geqslant\tfrac12.
\]
Here we used $2(1-\q)/(1+\q)\geqslant1$ and $\tau^{2-\q}\leqslant\tau$,
with the quotient understood by continuity at $\tau=1$.
This proves \eqref{en:mass}.
To prove \eqref{en:ratio}, note that $1-\tau\geqslant1-\tau^\q$
and $c_\Lambda|r_\bx-r_\by|^2\leqslant1$. By 
\eqref{DQ7} and $2c_\Lambda\leqslant1/2$, we have
\[
 \mathcal Q_\q(\bx,\by)\geqslant
 c_\Lambda x_1^{1+\q}
 \big[(1-\tau^\q)^2+2\tau^\q\big]|r_\bx-r_\by|^2,
\]
which gives \eqref{en:ratio}. Finally, by homogeneity,
$\mathcal Q_\q(\bx,(0,0))=(1+\q)\Phi_\q(\bx)$, which gives both
bounds at the origin.
\end{proof}

We next express the dissipation of $\Phi_\q$ in terms of
$\mathcal Q_\q$. For $f:\R^{2d}\to\R$ and $\boldsymbol h\in\R^{2d}$,
write
\[
 \begin{aligned}
 \delta^{(1)}_{\boldsymbol h}f(z)&:=f(z+\boldsymbol h)-f(z),\ \
 \delta^{(2)}_{\boldsymbol h}f(z):=
 \frac{f(z+\boldsymbol h)+f(z-\boldsymbol h)-2f(z)}{2}.
 \end{aligned}
\]
By the triangle inequality, we have
\begin{align}\label{Diff0}
 |\delta^{(1)}_{\boldsymbol h+\boldsymbol h'}f(z)|
 \leqslant|\delta^{(1)}_{\boldsymbol h}f(z)|
       +|\delta^{(1)}_{\boldsymbol h'}f(z+\boldsymbol h)|.
\end{align}
Moreover, for $f\in L^1$ and $g\in L^\infty$, a change of variables gives
\begin{align}\label{Diff}
 \int g\,\delta^{(2)}_{\boldsymbol h}f
 =-\frac12\int\delta^{(1)}_{\boldsymbol h}g\,\delta^{(1)}_{\boldsymbol h}f.
\end{align}
Let $0\leqslant\lambda\leqslant\Lambda<\infty$ with $\Lambda>0$.
We introduce the class
\[
 \mathcal C_{\lambda,\Lambda}:=\Big\{(f,g)\in[(L^1\cap L^\infty)(\R^{2d})]^2:
 f\geqslant0,\ \lambda f\leqslant|g|\leqslant\Lambda f,\ \
 \nabla^2f,\nabla^2g\in L^1\Big\}.
\]
Here the derivatives are understood in the distributional sense.
In particular, $\nabla f,\nabla g\in L^1$. Indeed, for any coordinate
vector $e_i$ and $u\in\{f,g\}$, Taylor's formula in distributions gives
\[
 \p_i u=\delta^{(1)}_{e_i}u-\int_0^1(1-t)\p_{ii}u(\cdot+te_i)\dd t.
\]
Recall that after the change of variables $(x,v)\mapsto(x-tv,v)$,
a velocity jump $h\in\R^d$ becomes $\Gamma_th=(-th,h)$.
For $(f,g)\in\mathcal C_{\lambda,\Lambda}$, $s\geqslant0$ and
$\q\in(0,1)$, define
\begin{align}\label{DD1}
\begin{split}
 \mathcal W^{(\q,\alpha)}_s(f,g)
 &:=-\int\nabla\Phi_\q(f,g)\cdot\mathcal L^{(\alpha)}_s(f,g)\\
 &=-\int\p_{x_1}\Phi_\q(f,g)\mathcal L^{(\alpha)}_sf
   -\int\p_{x_2}\Phi_\q(f,g)\mathcal L^{(\alpha)}_sg,
\end{split}
\end{align}
where
\begin{equation}\label{ker:generator}
 \mathcal L^{(\alpha)}_s f(z)
 :=\int_{\R^d}\delta_{\Gamma_sh}^{(2)}f(z)\,\nu(\dd h)
 =\int_0^\infty\!\!\!\int_{\mathbb S^{d-1}}
   \delta_{r\Gamma_s\theta}^{(2)}f(z)\,\Sigma(\dd\theta)
   \frac{\dd r}{r^{1+\alpha}}.
\end{equation}
By Taylor's formula and translation invariance, we have
\begin{align}\label{Dw1}
 \|\delta^{(2)}_{\Gamma_sh}f\|_1
 \leqslant C\min\{\|f\|_1,(1+s^2)|h|^2\|\nabla^2f\|_1\}.
\end{align}
Since $0<\alpha<2$, the right hand side is integrable with respect
to $\nu$.
Thus $\mathcal L_s^{(\alpha)}f,\mathcal L_s^{(\alpha)}g\in L^1$,
and \eqref{DD1} is well defined since
$|\nabla\Phi_\q(f,g)|\leqslant C_\Lambda f^\q$ by \eqref{1214:02}.
In particular, since $\Phi_q$ is convex for every $0<\q<1$, by \eqref{Diff} and Fubini's theorem, we have
\begin{align}\label{en:W-identity}
 \mathcal W^{(\q,\alpha)}_s(f,g)
=\frac12\iint
   \mathcal Q_\q\big((f(z),g(z)),
                    (f(z+\Gamma_sh),g(z+\Gamma_sh))\big)
          \,\nu(\dd h)\dd z\geqslant 0.
\end{align}

For a direction $\theta\in\mathbb S^{d-1}$, write
\begin{align}\label{SW1}
 \mathcal L_s^\theta f:=\int_0^\infty
     \delta^{(2)}_{\rho\Gamma_s\theta} f\,\frac{\dd \rho}{\rho^{1+\alpha}},
 \quad
  \mathcal L_s^{(\alpha)} f=\int_{\mathbb S^{d-1}}\mathcal L_s^\theta f\,\Sigma(\dd\theta).
\end{align}
The next lemma bounds the contribution of a single direction at
time $s$ by the dissipation averaged over all directions at later
times. The bound is uniform in $\theta$, even when $\theta$ lies
outside the support of $\Sigma$.
\begin{lemma}\label{Le23}
Let $0<\lambda\leqslant\Lambda$ and assume \eqref{main:spectral}.
For any $\eta>0$, there are $q_\eta=q_\eta(d,\Lambda)\in(0,1/3)$ and
$C_*=C_*(d,\alpha,\Sigma)>0$ such that for every $(f,g)\in
\mathcal C_{\lambda,\Lambda}$ with $\lambda f\leqslant g\leqslant\Lambda f$
and all $0<\q<q_\eta$, $s\geqslant0$, $r>0$ and $\theta\in\mathbb S^{d-1}$,
\begin{equation}\label{en:direction-comparison}
\int f^\q\,\mathcal L^\theta_s\big(g-\tfrac\lambda2 f\big)\dd z\leqslant\frac{C_*\eta}{\lambda r}
      \int_{r/4}^r\mathcal W_{s+u}^{(\q,\alpha)}
                     (f,g)\,\dd u,
\end{equation}
where $\mathcal W_{s+u}^{(\q,\alpha)}(f,g)$ is defined by \eqref{DD1}.
\end{lemma}
\begin{proof}
Fix $s\geqslant0$, $r>0$ and $\theta\in\mathbb S^{d-1}$.
Set $\phi:=g/f$, with the convention that $0/0=0$.
For $\rho>0$, set $\boldsymbol h=\rho\Gamma_s\theta$.
Then we have
\[
\begin{aligned}
&-\lambda\,\delta_{\boldsymbol h}^{(1)}f^\q(z)\,
             \delta_{\boldsymbol h}^{(1)}\big(g-\tfrac\lambda2 f\big)(z)\leqslant \q\big(f(z)\wedge f(z+\boldsymbol h)\big)^{1+\q}
                   |\delta_{\boldsymbol h}^{(1)}\phi(z)|^2.
\end{aligned}
\]
Indeed, if $f(z)\wedge f(z+\boldsymbol h)>0$, then the above inequality follows by Lemma~\ref{lem:scalar} with
\[
\begin{aligned}
r_1=f(z+\boldsymbol h),\quad r_2=f(z),\quad
c_1=\phi(z+\boldsymbol h)-\tfrac{\lambda}{2},\quad
c_2=\phi(z)-\tfrac{\lambda}{2},
\end{aligned}
\]
If $f(z)\wedge f(z+\boldsymbol h)=0$, then the left hand side
is nonpositive since $0\leqslant g-\tfrac\lambda2 f\leqslant\Lambda f$.

Next, we integrate the above inequality first over $z$ and then over
$\rho$ against $\dd\rho/\rho^{1+\alpha}$.
By \eqref{Diff} and \eqref{SW1}, we obtain
\[
\begin{aligned}
2\lambda\int f^\q\mathcal L_s^\theta\big(g-\tfrac\lambda2 f\big)\,\dd z
\leqslant \q\int_0^\infty\!\!\!\int
\big(f(z)\wedge f(z+\rho\Gamma_s\theta)\big)^{1+\q}
|\delta_{\rho\Gamma_s\theta}^{(1)}\phi(z)|^2
\frac{\dd z\,\dd\rho}{\rho^{1+\alpha}}=:I^\q_\theta(s).
\end{aligned}
\]
Now fix $\eta>0$. It remains to show that for
some $q_\eta\in(0,1/3)$ and all $0<\q<q_\eta$,
\begin{align}\label{en:direction-target}
I^\q_\theta(s)\leqslant\frac{2C_*\eta}{r}
\int_{r/4}^r\mathcal W_{s+u}^{(\q,\alpha)}(f,g)\,\dd u.
\end{align}
We divide the proof into three steps.

\smallskip
\noindent{\bf Step 1.} In this step, we let $N\mathrel:=2d$
and show that there exists $q_\eta\in(0,1/3)$ such that for any
$\q\in(0,q_\eta)$ and any sequence of points $\bx_j=(x_{j1},x_{j2})$
with $x_{j1}\geqslant0$ and $|x_{j2}|\leqslant\Lambda x_{j1}$,
\begin{equation}\label{en:chain}
\q(x_{01}\wedge x_{N1})^{1+\q}|r_{\bx_0}-r_{\bx_N}|^2
\leqslant\eta\sum_{j=1}^N\mathcal Q_\q(\bx_{j-1},\bx_j).
\end{equation}
If $x_{01}\wedge x_{N1}=0$, it is immediate.
Otherwise, by symmetry and homogeneity, we may assume
that $x_{01}=1\leqslant x_{N1}$.
Since the left-hand side of \eqref{en:chain} is bounded by $4\Lambda^2\q$,
we only need to consider the case
\begin{equation}\label{1226:00}
\mathcal Q_\q(\bx_{j-1},\bx_j)\leqslant4\Lambda^2 \q/\eta,
\qquad j=1,\ldots,N.
\end{equation}
Set $h_0=1$ and define
\[
h_j:=h_{j-1}\exp\left(-1-\frac{16\Lambda^2}{\eta h_{j-1}}\right),
\qquad j=1,\ldots,N.
\]
Let
\begin{equation}\label{1226:02}
\q_\eta:=\min\left\{\frac14,\frac{\log 2}{\log(1/h_N)},
                 \frac{\eta c_\Lambda h_N^{4/3}}{N}\right\}.
\end{equation}
We show that under \eqref{1226:00}, for every $\q\in(0,q_\eta)$,
\begin{equation}\label{1226:01}
x_{j1}\geqslant h_j,\qquad j=0,\ldots,N.
\end{equation}
We prove it by induction on $j$.
The case $j=0$ is clear since $x_{01}=h_0=1$.
Suppose that $x_{(j-1)1}\geqslant h_{j-1}$
for some $j\in\{1,\ldots,N\}$.
If $x_{j1}<h_j$, then, since $h_j<h_{j-1}/2$, we have
\[
x_{(j-1)1}-x_{j1}\geqslant h_{j-1}-h_j\geqslant\frac{h_{j-1}}2.
\]
Hence, by \eqref{en:mass},
\[
\begin{aligned}
\mathcal Q_\q(\bx_{j-1},\bx_j)
&\geqslant\frac{h_{j-1}}2\big(h_{j-1}^\q-h_j^\q\big)
\mathrel{=}\frac{\q h_{j-1}}2\int_{h_j}^{h_{j-1}}u^{\q-1}\,\dd u\\
&\geqslant\frac{\q h_{j-1}}4\log\frac{h_{j-1}}{h_j}
=\frac{\q h_{j-1}}4+\frac{4\Lambda^2\q}{\eta},
\end{aligned}
\]
where we have used the fact that
\[
u^\q\geqslant h_N^{\q_\eta}\geqslant1/2,
\quad \text{for any }u\in[h_j,h_{j-1}]\subseteq[h_N,1].
\]
This contradicts \eqref{1226:00} and hence proves \eqref{1226:01}.
Since $x_{j1}^{1+\q}\geqslant h_j^{1+\q}\geqslant
h_N^{1+\q}\geqslant h_N^{4/3}$, by the Cauchy--Schwarz inequality
and \eqref{en:ratio} of Lemma~\ref{en:coercivity-lemma} with $\lambda=0$, we get
\[
\q|r_{\bx_0}-r_{\bx_N}|^2
\leqslant Nq\sum_{j=1}^N|r_{\bx_{j-1}}-r_{\bx_j}|^2\leqslant\frac{Nq}{c_\Lambda h_N^{4/3}}
\sum_{j=1}^N\mathcal Q_\q(\bx_{j-1},\bx_j).
\]
This proves \eqref{en:chain} by \eqref{1226:02}.

\smallskip
\noindent{\bf Step 2.} In this step, we show that there exist
$\rho_*>0$ and a Borel set $\Omega\subseteq(\mathbb S^{d-1})^d$
with $\Sigma^{\otimes d}(\Omega)>0$ such that for any
$(\omega_1,\ldots,\omega_d)\in\Omega$, every $\theta\in\mathbb S^{d-1}$
admits a unique representation
\begin{align}\label{1226:05}
\theta=\sum_{i=1}^d c_i\omega_i
\quad \text{with}\quad \max_{1\leqslant i\leqslant d}|c_i|\leqslant\rho_*^{-d}.
\end{align}
Note that by \eqref{main:spectral} and compactness of the unit sphere,
\[
m:=\inf_{e\in\mathbb S^{d-1}}\int_{\mathbb S^{d-1}}
|e\cdot\omega|^2\,\Sigma(\dd\omega)>0.
\]
Recall that $M_\Sigma=\Sigma(\mathbb S^{d-1})$ and set
$\rho_*:=\sqrt{m/(2M_\Sigma)}\leqslant1/\sqrt2$.
For any linear subspace $H\subsetneq\R^d$, choose a unit vector $e_H\in H^\perp$. 
Writing $P_H$ for the orthogonal projection onto $H$, we have
$|e_H\cdot\omega|=|e_H\cdot(\omega-P_H\omega)|
 \leqslant\operatorname{dist}(\omega,H)$, and so
\[
m\leqslant\int_{\mathbb S^{d-1}}|e_H\cdot\omega|^2\,\Sigma(\dd\omega)
\leqslant\rho_*^2M_\Sigma+\Sigma\big(\omega:\operatorname{dist}(\omega,H)>\rho_*\big).
\]
Thus, for any linear subspace $H\subsetneq\R^d$,
\begin{equation}\label{en:away-from-H}
\Sigma\big(\omega:\operatorname{dist}(\omega,H)>\rho_*\big)\geqslant m/2.
\end{equation}
Denote by $\Omega$ the set of all $(\omega_1,\ldots,\omega_d)
\in(\mathbb S^{d-1})^d$ such that
\[
\operatorname{dist}\big(\omega_i,\operatorname{span}
          \{\omega_1,\ldots,\omega_{i-1}\}\big)\geqslant\rho_*,
        \quad i=2,\ldots,d.
\]
Applying \eqref{en:away-from-H} with
$H=\operatorname{span}\{\omega_1,\ldots,\omega_{i-1}\}$, $i=d,\ldots,2$,
and using Fubini's theorem, we~get
\[
\Sigma^{\otimes d}(\Omega)\geqslant M_\Sigma(m/2)^{d-1}
\geqslant(m/2)^d.
\]
Let $\Pi$ be the normalized probability measure of $\Sigma^{\otimes d}$ restricting
to $\Omega$. For $i=1,\ldots,d$, let $\Pi_i$ denote the $i$-th marginal
of $\Pi$. Then for every Borel set $B\subset\mathbb S^{d-1}$, we have
\begin{equation}\label{en:marginal}
\Pi_i(B)=\frac{\Sigma^{\otimes d}(\Omega\cap\{\omega_i\in B\})}
               {\Sigma^{\otimes d}(\Omega)}
\leqslant\frac{M_\Sigma^{d-1}}{(m/2)^d}\,\Sigma(B)
=:A\,\Sigma(B).
\end{equation}
For $(\omega_1,\ldots,\omega_d)\in\Omega$, set $H_0:=\{0\}$
and, for $i=1,\ldots,d$, define
\[
H_i:=\operatorname{span}\{\omega_1,\ldots,\omega_i\}, \quad v_i:=\omega_i-P_{H_{i-1}}\omega_i.
\]
The vectors $v_1,\ldots,v_d$ form the orthogonal basis
obtained from $\omega_1,\ldots,\omega_d$ by Gram--Schmidt orthogonalization.
Then, by the definition of $\Omega$, we have
\begin{equation}\label{en:det-lower}
\begin{aligned}
|\det(\omega_1,\ldots,\omega_d)|
=|\det(v_1,\ldots,v_d)|=\prod_{i=1}^d|v_i|
=\prod_{i=1}^d\operatorname{dist}\big(\omega_i,H_{i-1}\big)
\geqslant\rho_*^d.
\end{aligned}
\end{equation}
Therefore, by Cramer's rule and \eqref{en:det-lower},
every $\theta\in\mathbb S^{d-1}$ admits a unique representation
$$
\theta=\sum_{i=1}^d c_i\omega_i,\quad
|c_i|=\frac{|\det(\omega_1,\ldots,\omega_{i-1},\theta,\omega_{i+1},
\ldots,\omega_d)|}{|\det(\omega_1,\ldots,\omega_d)|}
\leqslant\rho_*^{-d},
$$
where the numerator is at most one by Hadamard's inequality.
This gives \eqref{1226:05}.

\smallskip
\noindent{\bf Step 3.} In this step, we prove \eqref{en:direction-target}.
We first decompose a jump along $\Gamma_s\theta$
into $2d$ jumps at two later times and apply \eqref{en:chain}.
Let $I_1:=[r/4,r/2]$ and $I_2:=[3r/4,r]$.
For any $(u_1,u_2)\in I_1\times I_2$, we set
\[
\beta_1:=\frac{u_2}{u_2-u_1},\qquad \beta_2:=-\frac{u_1}{u_2-u_1}.
\]
By construction, we have
\[
\beta_1+\beta_2=1,\qquad u_1\beta_1+u_2\beta_2=0,
\]
and by $u_2-u_1\geqslant r/4$, we also have
\[
|\beta_1|\leqslant4,\qquad |\beta_2|\leqslant2.
\]
Since $\Gamma_sh=(-sh,h)$, one sees that
\[
\Gamma_s\theta=\Gamma_{s+u_1}(\beta_1\theta)+\Gamma_{s+u_2}(\beta_2\theta),
\]
which, by \eqref{1226:05}, implies that for every
$(\omega_1,\ldots,\omega_d)\in\Omega$,
\begin{equation}\label{en:jump-split}
\Gamma_s\theta=\sum_{j=1}^2\sum_{i=1}^d\Gamma_{s+u_j}(\beta_j c_i\omega_i),
\quad |\beta_jc_i|\leqslant4\rho_*^{-d}.
\end{equation}
For $z\in\R^{2d}$ and $\rho>0$, set $z^\rho_0:=z$
and define $z_1^\rho,\ldots,z_{2d}^\rho$ recursively by
\begin{align}\label{Def8}
\left\{
\begin{aligned}
z^\rho_k&=z^\rho_{k-1}+\Gamma_{s+u_1}
        \big(\rho\beta_1c_k\omega_k\big),&& k=1,\ldots,d,\\
z^\rho_k&=z^\rho_{k-1}+\Gamma_{s+u_2}
        \big(\rho\beta_2c_{k-d}\omega_{k-d}\big),&& k=d+1,\ldots,2d.
\end{aligned}
\right.
\end{align}
By \eqref{en:jump-split} and \eqref{Def8}, we have
$z^\rho_{2d}=z+\rho\Gamma_s\theta$.
Set $U:=(f,g)$ and $\bx_k:=U(z^\rho_k)$ for $0\leqslant k\leqslant2d$.
Since $r_{\bx_k}=\phi(z^\rho_k)$, by \eqref{en:chain} we have
\begin{equation}\label{1226:03}
\q\big(f(z)\wedge f(z+\rho\Gamma_s\theta)\big)^{1+\q}
|\delta^{(1)}_{\rho\Gamma_s\theta}\phi(z)|^2
\leqslant\eta\sum_{k=1}^{2d}
\mathcal Q_\q\big(U(z^\rho_{k-1}),U(z^\rho_k)\big).
\end{equation}
For $\boldsymbol h\in\R^{2d}$, we define
\[
J(\boldsymbol h):=\int\mathcal Q_\q\big(U(z),U(z+\boldsymbol h)\big)\,\dd z.
\]
For fixed $\rho$, since the map $z\mapsto z^\rho_{k-1}$
in \eqref{Def8} is a translation,
by a change of variables,
\[
\int\mathcal Q_\q\big(U(z^\rho_{k-1}),U(z^\rho_k)\big)\,\dd z
=J(z^\rho_k-z^\rho_{k-1}).
\]
Then, integrating \eqref{1226:03} against $\dd z\,\dd\rho/\rho^{1+\alpha}$
and using \eqref{Def8}, we obtain
\[
I^\q_\theta(s)\leqslant\eta\sum_{j=1}^2\sum_{i=1}^d
\int_0^\infty J(\rho\beta_jc_i\Gamma_{s+u_j}\omega_i)
\frac{\dd\rho}{\rho^{1+\alpha}}.
\]
Moreover, by translation invariance and the symmetry of $\mathcal Q_\q$,
we have $J(-\boldsymbol h)=J(\boldsymbol h)$.
Hence, by a change of variables,
\[
\begin{aligned}
\int_0^\infty J(\rho\beta_jc_i\Gamma_{s+u_j}\omega_i)
\frac{\dd\rho}{\rho^{1+\alpha}}&=\int_0^\infty J(\rho|\beta_jc_i|\Gamma_{s+u_j}\omega_i)
\frac{\dd\rho}{\rho^{1+\alpha}}=|\beta_jc_i|^\alpha\int_0^\infty J(\rho\Gamma_{s+u_j}\omega_i)
\frac{\dd\rho}{\rho^{1+\alpha}}.
\end{aligned}
\]
Thus, by \eqref{en:jump-split},
\begin{align}\label{en:I-J}
I^\q_\theta(s)\leqslant\eta(4\rho_*^{-d})^\alpha
\sum_{j=1}^2\sum_{i=1}^d\int_0^\infty J(\rho\Gamma_{s+u_j}\omega_i)
\frac{\dd\rho}{\rho^{1+\alpha}}.
\end{align}
Since $I_\theta^\q(s)$ is independent of the choice of
$(\omega_1,\ldots,\omega_d)\in\Omega$, averaging \eqref{en:I-J}
with respect to probability measure $\Pi$, by Fubini's theorem, \eqref{en:marginal} and
\eqref{en:W-identity}, we obtain
\[
\begin{aligned}
I^\q_\theta(s)
&\leqslant\eta(4\rho_*^{-d})^\alpha dA\sum_{j=1}^2
   \int_0^\infty\!\!\!\int_{\mathbb S^{d-1}}
   J(\rho\Gamma_{s+u_j}\omega)\,\Sigma(\dd\omega)
   \frac{\dd\rho}{\rho^{1+\alpha}}\\
&=2\eta(4\rho_*^{-d})^\alpha dA\sum_{j=1}^2
   \mathcal W^{(\q,\alpha)}_{s+u_j}(f,g).
\end{aligned}
\]
Finally, we average the above inequality over
$I_1\times I_2$ with respect to the normalized Lebesgue measure.
Since $I_1$ and $I_2$ are disjoint
subintervals of $[r/4,r]$ with $|I_1|=|I_2|=r/4$,
and $\mathcal W^{(\q,\alpha)}\geqslant0$, we obtain
\[
I^\q_\theta(s)\leqslant\frac{8dA(4\rho_*^{-d})^\alpha\eta}{r}
\int_{r/4}^r\mathcal W_{s+u}^{(\q,\alpha)}(f,g)\,\dd u.
\]
This proves \eqref{en:direction-target} and hence
\eqref{en:direction-comparison} with $C_*=4dA(4\rho_*^{-d})^\alpha$.
\end{proof}

We turn to the drift term in the critical case $\alpha=1$.
To estimate a directional derivative by the dissipation along
the same line, we shall use the following elementary inequality.
\begin{lemma}\label{Le12}
Let $\xi,\eta\in\R^2$ be two column vectors and $H$ a $2\times2$ symmetric positive semidefinite matrix. Then
\[
 2|\det(\xi,\eta)|\sqrt{\det H}\leqslant \xi^\top H\xi+\eta^\top H\eta.
\]
\end{lemma}
\begin{proof}
Since $H$ is symmetric and positive semidefinite, we have
\begin{align*}
 \det(\xi,\eta)^2\det H
 &=\det\big((\xi,\eta)^\top H(\xi,\eta)\big)\\
 &=(\xi^\top H\xi)(\eta^\top H\eta)-(\xi^\top H\eta)^2\\
 &\leqslant\tfrac14(\xi^\top H\xi+\eta^\top H\eta)^2.
\end{align*}
Taking square roots gives the assertion.
\end{proof}

We apply Lemma~\ref{Le12} to the normal and tangential derivatives
of the Cauchy extension along a line. The factor $\sqrt\q$ in the following
estimate will allow us to absorb the drift term in
Section~\ref{sec:marks}.
\begin{lemma}\label{crit:line}
Let $\mf=(f_1,f_2):\R^n\to[0,\infty)\times\R$. Suppose that
$\mf\in L^1\cap L^\infty$, $\nabla^2\mf\in L^1$, and
$|f_2|\leqslant M f_1$ for some $0\leqslant M<\infty$. Then for all $v\in\R^n$ and $\q\in(0,1)$,
\begin{equation}\label{crit:line-bound}
 \left|\int_{\R^n} f_1^\q(v\cdot\nabla f_2)\right|
 \leqslant -\frac{\sqrt\q}{2\sqrt 2}\int_{\R^n} \nabla\Phi_\q(\mf)\cdot \mathcal A_v\mf,
 \end{equation}
where
\begin{equation}\label{FF1}
\mathcal A_v \mf(z)=\frac1\pi\int_0^\infty
 \frac{\mf(z+rv)+\mf(z-rv)-2\mf(z)}{r^2}\dd r.
 \end{equation}
\end{lemma}

\begin{proof}
Without loss of generality, we assume $v\not=0$ and write $\partial_v=v\cdot\nabla$.
For $t>0$, let $p_t(r):=\frac1\pi \frac{t}{t^2+r^2}$ be the
kernel of the Cauchy semigroup.
Define
$$
F(t,z):=(F_1,F_2)(t,z)=\int_\R p_t(r)\mf(z-rv)\dd r.
$$
Since $\p_{tt}p_t+\p_{rr}p_t=0$, and
noting that
\begin{align*}
\p_v F(t,z)=\int_{\mathbb R}p_t(r)(\p_v\mf)(z-rv)\dd r
=-\int_{\mathbb R}p_t(r)\p_r\mf(z-rv)\dd r=\int_{\mathbb R}\p_rp_t(r)\mf(z-rv)\dd r,
\end{align*}
one sees that
\begin{align}\label{FF}
\p_{tt}F+\p^2_vF=0,
\end{align}
and by $p_t(r)=t^{-1}p_1(t^{-1}r)$,
 \begin{equation}\label{crit:large-y}
|F_2|\leqslant M F_1,\ \ \|F(t,\cdot)\|_\infty\leqslant \|\mf\|_\infty,\
 \norm{\partial_tF(t)}_1+\norm{\dv F(t)}_1
 \leqslant\frac{C}{t}\norm{\mf}_1.
\end{equation}
Moreover,  by the approximate identity property of $p_t$, we have
 \begin{equation}\label{crit:tt}
\lim_{t\to 0}\|F(t,\cdot)-\mf\|_1=0,\quad \lim_{t\to 0}\|\p_vF(t)-\p_v\mf\|_1=0.
\end{equation}
Furthermore, since
$\int_{\mathbb R}\p_t p_t(r) \dd r=0$ and $\p_t p_t(r)=\frac{r^2-t^2}{\pi(r^2+t^2)^2}$, we have
\[
 \partial_tF(t)=\frac1\pi\int_0^\infty
 \frac{r^2-t^2}{(r^2+t^2)^2}
 [\mf(\cdot+rv)+\mf(\cdot-rv)-2\mf]\dd r.
\]
Since $\|\mf(\cdot+rv)+\mf(\cdot-rv)-2\mf\|_1\leqslant C(\|\mf\|_1+|v|^2\|\nabla^2\mf\|_1)(1\wedge r^2)$,
by dominated convergence, we have
\begin{equation}\label{crit:normal-trace}
\lim_{t\to 0}\|\partial_tF(t)-\Av\mf\|_1=0.
\end{equation}
Now, for any $\delta\in(0,1]$ and for $t>0$, we set
\[
 U_\delta(t,z)=(F_1(t,z)+\delta,F_2(t,z)),\quad S_\delta(t)=\int
          [\Phi_\q(U_\delta(t))-\delta^{1+\q}],
\]
and
\[
 P_\delta(t)=\int(F_1(t)+\delta)^\q\dv F_2(t).
\]
For fixed $\delta$, the derivatives of $\Phi_\q$ are bounded on
the range of $U_\delta$, and note that
$$
|\Phi_\q(U_\delta)-\delta^{1+\q}|\leqslant C_{M,\|\mf\|_\infty}F_1.
$$
For $j+k\leqslant2$, the map
$t\mapsto\p_t^j\p_r^k p_t$ is continuous in $L^1(\R)$ on $(0,\infty)$
by the explicit formula for $p_t$. Hence $\p_t^j\p_v^k F$ is
continuous in $t$ in $L^1\cap L^\infty$.
Thus we may
differentiate under the integral and integrate by parts in $v$.
By \eqref{FF}, we obtain
\begin{align*}
 S_\delta''(t)
 &=\int
 \left[(\p_tF)^\top \nabla^2\Phi_\q(U_\delta) \p_t F
             +\nabla\Phi_\q(U_\delta)\partial_{tt}F\right]\nonumber\\
 &=\int
 \left[(\p_tF)^\top \nabla^2\Phi_\q(U_\delta) \p_t F
             -\nabla\Phi_\q(U_\delta)\partial^2_vF\right]\nonumber\\
             &=\int
 \left[(\p_tF)^\top \nabla^2\Phi_\q(U_\delta) \p_t F
            +(\dv F)^\top \nabla^2\Phi_\q(U_\delta)(\dv F) \right],
             \end{align*}
 and also,
 \begin{align*}
 P_\delta'(t)
 &=\int     \left[\q(F_1+\delta)^{\q-1}\p_t F_{1}\dv F_2+(F_1+\delta)^\q\p_t\dv F_{2}\right]\nonumber\\
 &=\q\int(F_1+\delta)^{\q-1}
     \left[\p_t F_{1}\dv F_2-\p_tF_{2}\dv F_1\right].
\end{align*}
By \eqref{Ma1}, we also have
$$
 \det \nabla^2\Phi_\q(U_\delta)
 =2\q\,(F_1+\delta)^{2\q-2}
 \left[1+\q+(1-\q)\left(\frac{F_2}{F_1+\delta}\right)^2\right]
 \geqslant2\q\,(F_1+\delta)^{2\q-2}.
$$
By Lemma~\ref{Le12} with $\xi=\p_t F$, $\eta=\dv F$ and
$H=\nabla^2\Phi_\q(U_\delta)$, we get
\begin{equation}\label{crit:comparison}
 |P_\delta'(t)|
 \leqslant\frac{\sqrt \q}{2\sqrt{2}}S_\delta''(t).
\end{equation}
Since $|f_2|\leqslant M |f_1|$, $\nabla\Phi_\q(U_\delta)$ is uniformly bounded.
Thus, by \eqref{crit:large-y}, we have as $t\to\infty$,
\[
 P_\delta(t)\longrightarrow0,
 \quad S_\delta'(t)\longrightarrow0.
\]
Moreover, as $t\downarrow0$, the factors $(F_1+\delta)^\q$
and $\nabla\Phi_\q(U_\delta)$ are uniformly bounded and converge
in measure by \eqref{crit:tt}. Hence their integrals against any
fixed $L^1$ function converge. Using \eqref{crit:tt} and
\eqref{crit:normal-trace} for the differentiated factors, we get
\begin{align*}
 P_\delta(0):=\lim_{t\downarrow0}P_\delta(t)
=\int(f_1+\delta)^\q\dv f_2,\quad
S_\delta'(0):=\lim_{t\downarrow0}S_\delta'(t)
=\int\nabla\Phi_\q(f_1+\delta,f_2)\cdot\Av\mf.
\end{align*}
Integrating \eqref{crit:comparison}
over $(0,\infty)$ yields
\[
 \left|\int(f_1+\delta)^\q\dv f_2\right|
 \leqslant-\frac{\sqrt \q}{2\sqrt{2}}
      \int\nabla\Phi_\q(f_1+\delta,f_2)\cdot\Av\mf.
\]
Since $\partial_v f_2$ and $\Av\mf$ belong to $L^1$, by dominated
convergence, as $\delta\downarrow0$, we conclude \eqref{crit:line-bound}.
\end{proof}

We now combine the estimate along a line with the decomposition
of $\Gamma_s h$ used in Lemma~\ref{Le23}. To recover the divergence
from directional derivatives, recall that \eqref{main:spectral}
implies that the matrix
\[
 Q:=\left(\int_{\mathbb S^{d-1}}\theta\theta^{\mathsf T}
                                  \Sigma(\dd\theta)\right)^{-1}
\]
is well defined.
\begin{lemma}\label{Le27}
Let $b=(b_1,\cdots, b_d):\R^{2d}\to\R^d$ be a vector field.
Suppose that $(f,b_i)\in\mathcal C_{0,M}$, $i=1,\cdots,d$, for
some $M>0$. Let $\alpha=1$ and assume \eqref{main:spectral}.
Then for all $\q\in(0,1)$, $s\geqslant0$ and $r>0$, we have
\begin{align}\label{sd218}
\int f^\q ({\rm div}_s b)
 \leqslant (3\sqrt2 \|Q\|)\frac{\sqrt\q}{r}
 \sum_{i=1}^d\int_{r/4}^r\mathcal W^{(\q,1)}_{s+u}(f,b_i)\dd u,
\end{align}
where $\|Q\|$ denotes the operator norm,
${\rm div}_s b:=(\nabla_v-s\nabla_x)\cdot b$ and
$\mathcal W^{(\q,1)}_s$ is defined by \eqref{DD1}.
\end{lemma}
\begin{proof}
By the definition of $Q$, we have
\[
 \int_{\mathbb S^{d-1}}\theta(Q\theta)^{\mathsf T}\Sigma(\dd\theta)=I_d.
\]
It follows that
\[
 {\rm div}_s b=\int_{\mathbb S^{d-1}}\sum_{i=1}^d
      (Q\theta)_i\<\Gamma_s\theta,\nabla b_i\>\,\Sigma(\dd\theta).
\]
On the other hand, comparing \eqref{ker:generator} with \eqref{FF1}
for $\alpha=1$, we have
\begin{align}\label{Kj2}
 \mathcal L_s^{(1)}=\frac\pi2\int_{\mathbb S^{d-1}}
                 \mathcal A_{\Gamma_s\theta}\,\Sigma(\dd\theta).
\end{align}
Since $f^\q$ is bounded and $\nabla b_i\in L^1$, Fubini's theorem
gives
\begin{align}\label{Kj1}
 \int f^\q({\rm div}_s b)
 =\sum_{i=1}^d\int_{\mathbb S^{d-1}}(Q\theta)_i
 \left(\int f^\q\<\Gamma_s\theta,\nabla b_i\>\dd z\right)\Sigma(\dd\theta).
\end{align}
As in Step~3 of the proof of Lemma~\ref{Le23}, take
$u_1\in I_1=[r/4,r/2]$ and $u_2\in I_2=[3r/4,r]$. Then
\[
 \Gamma_s\theta=\sum_{j=1}^2\beta_j\Gamma_{s+u_j}\theta,\qquad
 \beta_1=\frac{u_2}{u_2-u_1},\quad
 \beta_2=-\frac{u_1}{u_2-u_1},\quad |\beta_j|\leqslant4.
\]
Apply \eqref{crit:line-bound} of Lemma~\ref{crit:line} to
$\mf=(f,b_i)$ with $v=\Gamma_{s+u_j}\theta$.
Since $|(Q\theta)_i|\leqslant\|Q\|$,
it follows from \eqref{Kj1}, \eqref{Kj2} and \eqref{DD1} that
\begin{align*}
 \left|\int f^\q({\rm div}_s b)\right|
 &\leqslant-\frac{\sqrt\q\,\|Q\|}{2\sqrt2}
   \sum_{i=1}^d\sum_{j=1}^2|\beta_j|
   \int_{\mathbb S^{d-1}}\!\!\int
   \nabla\Phi_\q(f,b_i)\cdot\mathcal A_{\Gamma_{s+u_j}\theta}(f,b_i)
                 \dd z\,\Sigma(\dd\theta)\\
 &=\frac{\sqrt\q\,\|Q\|}{\pi\sqrt2}
     \sum_{i=1}^d\sum_{j=1}^2|\beta_j|
          \mathcal W^{(\q,1)}_{s+u_j}(f,b_i).
\end{align*}
Using $|\beta_j|\leqslant4$ and averaging over $I_1\times I_2$
as in Lemma~\ref{Le23}, we obtain
\[
 \left|\int f^\q({\rm div}_s b)\right|
 \leqslant\frac{8\sqrt2}{\pi}\|Q\|\frac{\sqrt\q}{r}
 \sum_{i=1}^d\int_{r/4}^r\mathcal W^{(\q,1)}_{s+u}(f,b_i)\dd u.
\]
Since $8/\pi<3$, this proves \eqref{sd218}.
\end{proof}

\section{Mollifying kernel}\label{sec:Molli}

In this section we construct the kernel used to mollify the law of
the transformed process in Section~\ref{sec:marks}. Let
$(L_t)_{t\geqslant0}$ be the symmetric $\alpha$-stable process with
L\'evy measure $\nu$. For $\sigma>0$ and $0\leqslant s<t<\infty$, define
\begin{align}\label{Df10}
G_{s,t}:=\sigma^{1/\alpha}\int_s^t
 \left(\frac{t-r}{t-s}\right)^{1/\alpha}\Gamma_r\dd L_r\in\R^{2d},
\end{align}
where $\Gamma_rh=(-rh,h)$. Set
\begin{equation}\label{eq:kappa}
\chi=d+\tfrac{2d}{\alpha}.
\end{equation}
Although each $\Gamma_r$ has rank $d$, the directions $\Gamma_r h$
vary with $r$. We first show that this gives a smooth density in
the whole phase space, even when $\Sigma$ is singular.
\begin{lemma}\label{lem:intrinsic}
Under \eqref{main:spectral}, for each $0\leqslant s<t$, the random
variable $G_{s,t}$ has a smooth even density $\mathfrak g_{s,t}$.
For every integer $j\geqslant0$, we have
\begin{equation}\label{eq:reg}
 \nabla^j\mathfrak g_{s,t}\in L^1(\R^{2d})\cap L^\infty(\R^{2d}).
\end{equation}
Moreover, for all $(x,v)\in\R^{2d}$,
\begin{equation}\label{eq:kernel-scaling}
 \mathfrak g_{s,t}(x,v)
 =(t-s)^{-\chi}\mathfrak g_{0,1}\left((t-s)^{-1-1/\alpha}(x+sv),(t-s)^{-1/\alpha}v\right).
\end{equation}
\end{lemma}
\begin{proof}
By the L\'evy--Khintchine formula, we have
\begin{align}\label{ds1}
\E\e^{{\rm i}\eta\cdot L_t}=\e^{-t\psi_\nu(\eta)},\quad t>0,
\end{align}
where
$\psi_\nu(\eta)=\int(1-\cos(\eta\cdot h))\nu(\dd h)$. Note that by \eqref{main:nu} and a change of variable,
\begin{align}
    \psi_\nu(\eta)=\int_0^\infty\!\!\!\int_{\mathbb S^{d-1}}(1-\cos(\eta\cdot \theta r))\frac{\dd r}{r^{1+\alpha}}\Sigma(\dd\theta)
=c_\alpha\int_{\mathbb S^{d-1}}|\eta\cdot\theta|^\alpha\Sigma(\dd\theta),\label{1214:00}
\end{align}
where $c_\alpha:=\int_0^\infty(1-\cos r)r^{-1-\alpha}\dd r \in(0,+\infty)$. In particular, by \eqref{main:spectral},
the continuous function
$\eta\mapsto\int_{\mathbb S^{d-1}}|\eta\cdot\theta|^\alpha\Sigma(\dd\theta)$
has a strictly positive minimum on $\mathbb S^{d-1}$, and
\begin{equation}\label{ker:elliptic-symbol}
 \lambda_\nu|\eta|^\alpha\leqslant\psi_\nu(\eta)
                       \leqslant\Lambda_\nu|\eta|^\alpha,
\end{equation}
where $0<\lambda_\nu\leqslant\Lambda_\nu<\infty$ depend only on
$\alpha,d,\Sigma$.
Since $(\xi,\eta)\cdot\Gamma_r h=(\eta-r\xi)\cdot h$, by \eqref{ds1}
and the independence of the increments of $L$, we have
\begin{align}\label{eq:kernel-chf}
 \E \e^{{\rm i}(\xi,\eta)\cdot G_{s,t}}
 &=
\exp\bigl(-\Psi_{s,t}(\xi,\eta)\bigr),
\end{align}
where
\begin{align}\label{eq:kernel-exponent}
\Psi_{s,t}(\xi,\eta)=\sigma\int_s^t\frac{t-r}{t-s}
                   \psi_\nu(\eta-r\xi)\,\dd r.
\end{align}
Indeed, for step functions in \eqref{Df10} the characteristic
function is a product of the characteristic functions of the
increments. Approximating the continuous integrand uniformly by
step functions and using $\psi_\nu(a\eta)=|a|^\alpha\psi_\nu(\eta)$,
we obtain \eqref{eq:kernel-exponent}.

Now, by \eqref{ker:elliptic-symbol} and the change of variable $r=s+u(t-s)$, one sees that
\begin{align*}
   \Psi_{s,t}(\xi,\eta)&\geqslant \sigma\lambda_\nu\int_s^t\frac{t-r}{t-s}|\eta-r\xi|^\alpha\dd r\\
   &=\sigma\lambda_\nu(t-s)\int_0^1(1-u)|\eta-s\xi-u(t-s)\xi |^\alpha\dd u\\
   &\geqslant c_1\sigma\lambda_\nu(t-s)\bigl(|(t-s)\xi|^2+|\eta-s\xi|^2\bigr)^{\alpha/2},
\end{align*}
where
$$
c_1:=\inf_{a,b\in\mathbb R^d: |a|^2+|b|^2=1}\int_0^1(1-u)|a-ub|^\alpha\dd u>0.
$$
Moreover, by the Cauchy--Schwarz inequality,
\[
 |\eta|^2
 \leqslant\big((t-s)^2+4s^2\big)
 \left(\frac{|\eta-s\xi|^2}{(t-s)^2}+\frac{|\xi|^2}{4}\right).
\]
Since $(t-s)^2+4s^2\leqslant(t+s)^2$, we have
\begin{align*}
    \Psi_{s,t}(\xi,\eta)&\geqslant c_1\sigma\lambda_\nu(t-s)^{1+\alpha}\left(\tfrac{3|\xi|^2}4+\tfrac{|\eta|^2}{(t+s)^2}\right)^{\alpha/2}.
\end{align*}
Hence, for fixed $s<t$, the characteristic function of $G_{s,t}$
is integrable against any polynomial function of $(\xi,\eta)$. By Fourier inversion,
$G_{s,t}$ has a smooth density with bounded derivatives of all orders,
given by
\begin{align}\label{Ds1}
\mathfrak g_{s,t}(x,v)=(2\pi)^{-2d}\int_{\R^{2d}}\e^{-{\rm i}(x,v)\cdot(\xi,\eta)-\Psi_{s,t}(\xi,\eta)}\dd\xi\dd\eta.
\end{align}
Since $\nu$ is symmetric, $\Psi_{s,t}$ is real and even, and
$\mathfrak g_{s,t}$ is even.
Moreover, by \eqref{1214:00} and the change of variable
$r=s+u(t-s)$ in \eqref{eq:kernel-exponent}, we have
\[
\Psi_{s,t}(\xi,\eta)
 =\Psi_{0,1}\bigl((t-s)^{1+1/\alpha}\xi,\,
   (t-s)^{1/\alpha}(\eta-s\xi)\bigr).
\]
Substituting $\xi'=(t-s)^{1+1/\alpha}\xi$ and
$\eta'=(t-s)^{1/\alpha}(\eta-s\xi)$ in \eqref{Ds1}, we have
\[
 x\cdot\xi+v\cdot\eta
 =(t-s)^{-1-1/\alpha}(x+sv)\cdot\xi'
    +(t-s)^{-1/\alpha}v\cdot\eta',
\]
which gives \eqref{eq:kernel-scaling}.

To prove \eqref{eq:reg}, by \eqref{eq:kernel-scaling}, it suffices to consider $(s,t)=(0,1)$. We decompose $L=L^{(1)}+L^{(2)}$ into two independent symmetric
L\'evy processes with L\'evy measures $\nu|_{B_1}$ and $\nu|_{B_1^c}$,
respectively. We then define
$G^{(i)}_{s,t}$ by replacing $L$ with $L^{(i)}$ in \eqref{Df10}.
Let $\Psi^{(i)}_{0,1}(\xi,\eta)$ be the characteristic exponent of
$G^{(i)}_{0,1}$. By the L\'evy--Khintchine formula, we have
\[
 \Psi^{(1)}_{0,1}(\xi,\eta)
 =\int_0^1\!\!\!\int_{B_1}
   \bigl[1-\cos\bigl(\sigma^{1/\alpha}(1-r)^{1/\alpha} (\eta-r\xi)\cdot h\bigr)\bigr]
                   \nu(\dd h)\dd r
\]
and
\begin{align*}
    \Psi^{(2)}_{0,1}(\xi,\eta)
 =\int_0^1\!\!\!\int_{B_1^c}
   \bigl[1-\cos\bigl(\sigma^{1/\alpha}(1-r)^{1/\alpha} (\eta-r\xi)\cdot h\bigr)\bigr]
                   \nu(\dd h)\dd r\leqslant 2\nu(B_1^c).
\end{align*}
Since $L^{(1)}$ and $L^{(2)}$ are independent, one sees that
\[
 \Psi^{(1)}_{0,1}(\xi,\eta)
 =\Psi_{0,1}(\xi,\eta)-\Psi^{(2)}_{0,1}(\xi,\eta)\geqslant c|(\xi,\eta)|^\alpha-2\nu(B_1^c).
\]
Using $|\sin a|\leqslant |a|$ for the first derivative and the
boundedness of the derivatives of the cosine for the higher order
ones, we obtain
\begin{align*}
 |\nabla_{(\xi,\eta)}\Psi^{(1)}_{0,1}(\xi,\eta)|
 &\leqslant C|(\xi,\eta)|\int_{B_1}|h|^2\nu(\dd h),\\
 |\nabla_{(\xi,\eta)}^k\Psi^{(1)}_{0,1}(\xi,\eta)|
 &\leqslant C_k\int_{B_1}|h|^k\nu(\dd h)<\infty,\qquad k\geqslant2.
\end{align*}
Together with the lower bound for
$\Psi^{(1)}_{0,1}$, these estimates show that
$\e^{-\Psi^{(1)}_{0,1}}$ is a Schwartz function.
Its Fourier inverse $\mathfrak g^{(1)}_{0,1}$ is thus a
nonnegative Schwartz probability density.
Finally, by independence, we have
\[
 \mathfrak g_{0,1}(z)
 =\E\mathfrak g^{(1)}_{0,1}(z-G^{(2)}_{0,1}),
 \quad
 \|\nabla^j\mathfrak g_{0,1}\|_1
 \leqslant\|\nabla^j\mathfrak g^{(1)}_{0,1}\|_1<\infty.
\]
This proves \eqref{eq:reg} and completes the proof.
\end{proof}
We have the following consequence.
\begin{corollary}
For all $0\leqslant s<t$ and $h\in\R^d$, we have
\begin{align}
 \|\mathfrak g_{s,t}\|_\infty&=(t-s)^{-\chi}\|\mathfrak g_{0,1}\|_\infty ,\label{1217:01}\\
 \|(\nabla_v-s\nabla_x)\mathfrak g_{s,t}\|_1&=(t-s)^{-1/\alpha}
 \|\nabla_v\mathfrak g_{0,1}\|_1\label{ker:sup}
 \end{align}
 and
\begin{align}
 \|\delta_{\Gamma_sh}^{(2)}\mathfrak g_{s,t}\|_1
 &\leqslant\min\left\{2,\tfrac{|h|^2}{2}(t-s)^{-2/\alpha}
                   \|\nabla^2_v\mathfrak g_{0,1}\|_1\right\}.
 \label{ker:aligned-shift}
\end{align}
\end{corollary}
\begin{proof}
The first two identities follow from \eqref{eq:kernel-scaling}.
For \eqref{ker:aligned-shift}, set $a=(t-s)^{-1/\alpha}h$.
By the change of variables and the integral Taylor formula, we have
\begin{align*}
2\|\delta_{\Gamma_s h}^{(2)}\mathfrak g_{s,t}\|_1
 &=\int_{\R^{2d}}
 \left|\mathfrak g_{0,1}(y,w+a)+\mathfrak g_{0,1}(y,w-a)
                         -2\mathfrak g_{0,1}(y,w)\right|\dd y\dd w\\
 &\leqslant |a|^2\int_0^1(1-\theta)\int_{\R^{2d}}
 \left[|\nabla_v^2\mathfrak g_{0,1}(y,w+\theta a)|
       +|\nabla_v^2\mathfrak g_{0,1}(y,w-\theta a)|\right]
                        \dd y\dd w\dd\theta\\
 &=|a|^2\|\nabla_v^2\mathfrak g_{0,1}\|_1.
\end{align*}
On the other hand, $\|\delta_{\Gamma_s h}^{(2)}\mathfrak g_{s,t}\|_1
\leqslant2\|\mathfrak g_{s,t}\|_1=2$. This proves \eqref{ker:aligned-shift}.
\end{proof}

In Section~\ref{sec:marks} we shall use $\partial_s\mathfrak g_{s,t}$
to derive the equation for the mollified law and
$\partial_t\mathfrak g_{s,t}$ to estimate the dissipation.
Recall $\mathcal L_r^{(\alpha)}$ from \eqref{ker:generator} and set,
for $0\leqslant s<t$,
\begin{equation}\label{ker:gen1}
\mathcal H_{s,t}=\int_s^t\frac{t-r}{(t-s)^2}\mathcal L^{(\alpha)}_r\dd r.
\end{equation}

\begin{lemma}\label{lem:kernel-derivatives}
The map $(s,t)\mapsto\mathfrak g_{s,t}$ is continuously
differentiable in $L^1(\R^{2d})\cap C_b^2(\R^{2d})$ for
$0\leqslant s<t$, with the right derivative in $s$ at $s=0$.
For every $z\in\R^{2d}$, we have
\begin{equation}\label{eq:kernel-s}
 \partial_s\mathfrak g_{s,t}(z)
 =\sigma\left(\mathcal H_{s,t}-\mathcal L^{(\alpha)}_s\right)\mathfrak g_{s,t}(z)
\end{equation}
and
\begin{equation}\label{eq:kernel-r}
 \partial_t\mathfrak g_{s,t}(z)
 =\sigma\int_s^t\frac{r-s}{(t-s)^2}
      \mathcal L^{(\alpha)}_r\mathfrak g_{s,t}(z)\dd r.
\end{equation}
\end{lemma}
\begin{proof}
By Lemma \ref{lem:intrinsic}, it suffices to show \eqref{eq:kernel-s} and \eqref{eq:kernel-r}.
For any $(\xi,\eta)\in\R^{2d}$, by \eqref{eq:kernel-exponent}, we have
\[
 \partial_s\Psi_{s,t}(\xi,\eta)
 =\frac{\Psi_{s,t}(\xi,\eta)}{t-s}-\sigma\psi_\nu(\eta-s\xi),
\]
and
\[
 \partial_t\Psi_{s,t}(\xi,\eta)
 =\sigma\int_s^t\frac{(r-s)}{(t-s)^2}\psi_\nu(\eta-r\xi)\dd r .
\]
By the definition and \eqref{eq:kernel-chf}, we note that
$$\widehat{\mathcal L^{(\alpha)}_r\mathfrak g_{s,t}}
 =-\psi_\nu(\eta-r\xi)\widehat{\mathfrak g}_{s,t},\quad
\hat{\mathfrak g}_{s,t}=\e^{-\Psi_{s,t}}.
$$
Thus the right-hand sides of \eqref{eq:kernel-s} and
\eqref{eq:kernel-r} have the Fourier transforms
$$-(\partial_s\Psi_{s,t})\hat{\mathfrak g}_{s,t}
=\partial_s\hat{\mathfrak g}_{s,t},\quad
-(\partial_t\Psi_{s,t})\hat{\mathfrak g}_{s,t}
=\partial_t\hat{\mathfrak g}_{s,t}.
$$
For $0\leqslant s<t\leqslant T$ with $t-s\geqslant\varepsilon>0$,
the lower bound for $\Psi_{s,t}$ in the proof of Lemma~\ref{lem:intrinsic}
and \eqref{ker:elliptic-symbol} give
\[
 \Psi_{s,t}(\xi,\eta)\geqslant c_{\varepsilon,T}|(\xi,\eta)|^\alpha,
 \quad
 |\partial_s\Psi_{s,t}|+|\partial_t\Psi_{s,t}|
 \leqslant C_{\varepsilon,T}|(\xi,\eta)|^\alpha.
\]
Hence we may differentiate \eqref{Ds1} under the integral, also
after any number of spatial differentiations. Fourier inversion
now yields \eqref{eq:kernel-s} and \eqref{eq:kernel-r} pointwise.
\end{proof}

To pass to the diagonal in Section~\ref{sec:marks}, we shall use
the following moment estimate.
\begin{lemma}\label{Le31}
For any $\beta\in(0,\alpha)$, there is a constant
$C=C(\alpha,d,\Sigma,\beta)>0$ such that for all $0\leqslant s<t$,
\[
 \E|G_{s,t}|^\beta\leqslant C\sigma^{\beta/\alpha}
 \big[(t-s)^{\beta/\alpha}+(t^{1+\alpha}-s^{1+\alpha})^{\beta/\alpha}\big].
\]
\end{lemma}
\begin{proof}
Let $f:[0,t]\to\R$ be a deterministic Borel function with
$\int_0^t|f_r|^\alpha\dd r<\infty$.
By \eqref{ds1} and the homogeneity of $\psi_\nu$, as in \eqref{eq:kernel-chf}, we have
\[
 \E \e^{{\rm i}\langle\xi,\int_0^t f_r\dd L_r\rangle}
 =\exp\left(-\psi_\nu(\xi)\int_0^t|f_r|^\alpha\dd r\right),
 \quad \xi\in\R^d.
\]
Hence
\[
 \int_0^t f_r\dd L_r
 \;\stackrel{(d)}{=}\;
 \left(\int_0^t|f_r|^\alpha\dd r\right)^{1/\alpha}L_1,
\]
and then
\[
 \E\left|\int_0^t f_r\dd L_r\right|^\beta
 =\left(\int_0^t|f_r|^\alpha\dd r\right)^{\beta/\alpha}
       \E|L_1|^\beta.
\]
Here $\E|L_1|^\beta<\infty$ since the small jump part has
finite second moment and the large jump part is compound Poisson
with $\int_{B_1^c}|h|^\beta\nu(\dd h)<\infty$. Applying this identity to the two $d$-dimensional components of
$G_{s,t}$ in \eqref{Df10} and using
$|(x,v)|^\beta\leqslant C_\beta(|x|^\beta+|v|^\beta)$, we obtain
\[
 \E|G_{s,t}|^\beta
 \leqslant C\sigma^{\beta/\alpha}
 \left[
 \left(\int_s^t\frac{t-r}{t-s}\dd r\right)^{\beta/\alpha}
 +\left(\int_s^t r^\alpha\frac{t-r}{t-s}\dd r\right)^{\beta/\alpha}
 \right],
\]
which gives the result since $(t-r)/(t-s)\leqslant1$ and
$\int_s^t r^\alpha\dd r=(t^{1+\alpha}-s^{1+\alpha})/(1+\alpha)$.
\end{proof}
\section{Proof of Theorem~\ref{main:krylov}}\label{sec:marks}

Throughout this section we assume that \eqref{main:nu}--\eqref{main:intensity}
and Assumption~\ref{main:weighted} hold. By
Remark~\ref{rem:weighted-holder}, we may take $c_s$ even in $\theta$.
Let $(\mathsf X_t,\mathsf V_t)$ be given by \eqref{main:sde}.
To remove the transport term, for $t\geqslant 0$,  we define the process
\begin{equation}\label{pr:shear}
 \mathsf Z_t:=(\mathsf X_t-t\mathsf V_t,\mathsf V_t),\quad \mu_t:=\Law(\mathsf Z_t).
\end{equation}
Recall that $\Gamma_t h=(-th,h)$. By the product rule, we have
\begin{align*}
\dd \mathsf Z_t=\Gamma_t\dd \mathsf V_t
&=\1_{\alpha\in[1,2)}\Gamma_tb_t\dd t+\int_{\R^d}\int_{\R_+}
   \ind_{(0,\kappa_t(h)]}(\zeta)\Gamma_t h\,
                    \widetilde N(\dd t,\dd h,\dd\zeta).
\end{align*}
To write the equation for $\mu_s$, we introduce the
conditional expectations
\begin{align*}
 B_s(z)&:=\E[b_s\mid\mathsf Z_s=z],&
 K_s(z,h)&:=\E[\kappa_s(h)\mid\mathsf Z_s=z],\\
 C_s(z,\theta)&:=\E[c_s(\theta)\mid\mathsf Z_s=z],&
 R_s(z,h)&:=K_s(z,h)-C_s(z,\widehat h).
\end{align*}
Here we take jointly Borel measurable versions. For instance, $C$ is
the Radon-Nikodym derivative determined by
\[
 \int F(s,z,\theta)C_s(z,\theta)\,\mu_s(\dd z)\Sigma(\dd\theta)\dd s
 =\int \E[F(s,\mathsf Z_s,\theta)c_s(\theta)]\,\Sigma(\dd\theta)\dd s
\]
for all nonnegative Borel functions $F$.  By changing the versions
on null sets and symmetrizing, we may suppose that $|B|\leqslant M_b$,
$\lambda\leqslant C,K\leqslant\Lambda$ and that $C,K$ are even in
their last variables. By \eqref{main:nu} the identity for $C$ also
holds with $\theta=\widehat h$ and test functions of $(s,z,h)$
integrated against $\nu(\dd h)$. Thus $R$ represents the conditional
expectation of $\kappa_s(h)-c_s(\widehat h)$. In particular, for
$\dd s\,\nu(\dd h)$-almost every $(s,h)$,
\begin{equation}\label{en5}
 \|R_s(\cdot,h)\mu_s\|_{\mathrm{TV}}
 \leqslant\E|\kappa_s(h)-c_s(\widehat h)|\leqslant\Lambda-\lambda .
\end{equation}
By \eqref{main:weighted-bound}, for almost every $s$, we have
\begin{equation}\label{en:weighted-mark}
\|B_s\mu_s\|_{\rm TV}\leqslant M_b,\quad
\int_{B_1}|h|^{\alpha-\beta}\|R_s(\cdot,h)\mu_s\|_{\mathrm{TV}}\,
             \nu(\dd h)\leqslant M_\kappa .
\end{equation}

We first derive the Fokker--Planck equation for $\mu_s$ in weak form.
\begin{lemma}\label{lem:weak-law}
The map $s\mapsto\mu_s$ is narrowly continuous. For every
$\varphi\in C(\R_+;C_b^2(\R^{2d}))$ with weak time derivative
$\p_t\varphi\in L^1_{\rm loc}(\R_+;C_b^2(\R^{2d}))$ and every $t\geqslant0$,
we have
\begin{equation}\label{pr:weak-identity}
\begin{split}
 \mu_t(\varphi_t)=\mu_0(\varphi_0)+\int_0^t
      \mu_s(\p_s\varphi_s+\mathcal L^K_s\varphi_s)\dd s+\1_{\alpha\in[1,2)}\int_0^t\mu_s(\mathcal D^B_s\varphi_s)\dd s,
\end{split}
\end{equation}
where
\begin{equation}\label{eq:Bb}
 \mathcal D^B_sf(z):=B_s(z)\cdot(\nabla_v-s\nabla_x)f(z),
\end{equation}
and
\begin{equation}\label{eq:Au}
\mathcal L^K_sf(z):=\int_{\R^d}\delta^{(2)}_{\Gamma_s h}f(z)K_s(z,h)\nu(\dd h).
\end{equation}
\end{lemma}
\begin{proof}
Since the compensator of $N$ has no atoms in time,
$\PP(\mathsf Z_t=\mathsf Z_{t-})=1$ for each $t>0$. Thus the
c\`adl\`ag process $\mathsf Z$ is continuous in probability and
$s\mapsto\mu_s$ is narrowly continuous.
Suppose first that $\varphi$ is smooth in time. By It\^o's formula (see
\cite[Theorem~2.1]{GW}), we have
\begin{align*}
\E\varphi_t(\mathsf Z_t)&=\E\varphi_0(\mathsf Z_0)+\int^t_0\E(\p_s\varphi_s(\mathsf Z_s))\dd s
+\int_0^t\!\!\!\int_{\R^d}
     \E[\delta^{(2)}_{\Gamma_sh}\varphi_s(\mathsf Z_s)\kappa_s(h)]\nu(\dd h)\dd s\\
&\quad+\1_{\alpha\in[1,2)}\int^t_0\E[b_s\cdot(\nabla_v -s\nabla_x)\varphi_s(\mathsf Z_s)]\dd s\\
     &=\E\varphi_0(\mathsf Z_0)+\int^t_0\E(\p_s\varphi_s(\mathsf Z_s))\dd s
     +\int_0^t\!\!\!\int_{\R^d}
     \E[\delta^{(2)}_{\Gamma_sh}\varphi_s(\mathsf Z_s) K_s(\mathsf Z_s,h)]\nu(\dd h)\dd s\\
&\quad+\1_{\alpha\in[1,2)}\int^t_0\E[B_s(\mathsf Z_s)\cdot(\nabla_v -s\nabla_x)\varphi_s(\mathsf Z_s)]\dd s,
\end{align*}
where we have used the symmetry of $\kappa_s$ and $\nu$, as well as that
the compensated jump integral for $\varphi$ is square integrable.
For general $\varphi$, it follows by a standard approximation of mollifying the time variable.
\end{proof}

We now mollify $\mu_s$ and the measures obtained by weighting
$\mu_s$ with the coefficients in \eqref{pr:weak-identity}. Let
$\mathfrak g_{s,t}$ be the kernel of Lemma~\ref{lem:intrinsic}
with $\sigma=\lambda/2$. For $0\leqslant s<t$, define
\begin{equation}\label{eq:smoothed}
 \mathfrak p_{s,t}(z):=(\mathfrak g_{s,t}*\mu_s)(z),\quad
 \mathfrak B_{s,t}(z):=(\mathfrak g_{s,t}*(B_s\mu_s))(z)
\end{equation}
and
\[
 \mathfrak C^\theta_{s,t}(z):=[\mathfrak g_{s,t}*(C_s(\cdot,\theta)\mu_s)](z),
 \quad
 \mathfrak R_{s,t}(z,h):=[\mathfrak g_{s,t}*(R_s(\cdot,h)\mu_s)](z).
\]
These functions are jointly Borel measurable in their respective
variables since $s\mapsto\mu_s$ is narrowly continuous and the
coefficients are Borel measurable. By the nonnegativity of
$\mathfrak g_{s,t}$, for all $s<t$ and $\theta\in\mathbb S^{d-1}$, we have
\begin{align}\label{MM1}
 |\mathfrak B_{s,t}|\leqslant M_b\mathfrak p_{s,t},\ \
 \lambda\mathfrak p_{s,t}\leqslant\mathfrak C^\theta_{s,t}\leqslant\Lambda\mathfrak p_{s,t}.
\end{align}
Fix $\q\in(0,1/3)$. With $\Phi_\q$ as in \eqref{En1}, define
\begin{equation}\label{en:energies}
\begin{aligned}
 \mathcal E_{s,t}:=\int\mathfrak p_{s,t}^{1+\q},\ \
 \mathcal V^b_{s,t}:=\sum_{i=1}^d
       \int\Phi_\q(\mathfrak p_{s,t},\mathfrak B^i_{s,t}),\ \
 \mathcal V^c_{s,t}:=\int_{\mathbb S^{d-1}}\!\!\int
    \Phi_\q(\mathfrak p_{s,t},\mathfrak C^\theta_{s,t})\dd z\,\Sigma(\dd\theta).
\end{aligned}
\end{equation}
By \eqref{MM1}, \eqref{en:energies}
and our convention at the origin, we have
\begin{equation}\label{en:budget}
0\leqslant \mathcal V^b_{s,t}\leqslant(d+M_b^2)\mathcal E_{s,t},\quad
0\leqslant \mathcal V^c_{s,t}\leqslant(1+\Lambda^2)M_\Sigma\mathcal E_{s,t}.
\end{equation}

The following lemma relates the variation of $\mathcal E_{s,t}$
in $s$ to the dissipation of $\mathcal V^c_{s,t}$ and
$\mathcal V^b_{s,t}$ in $t$. The factors $\eta$ and $\sqrt\q$
will allow us to absorb both contributions after integration in
$s, t$.
\begin{lemma}\label{lem:regularity}
Let $\eta>0$ and $0<\q<q_\eta$, where $q_\eta$ is given in
Lemma~\ref{Le23}.
For every $s<t$, $\mathfrak p_{s,t}$ is smooth in $z$. For fixed
$s$, the functions $t\mapsto\mathcal V^c_{s,t}$ and
$t\mapsto\mathcal V^b_{s,t}$ are continuously differentiable and
nonincreasing on $(s,\infty)$. For fixed $t>0$, the map
$s\mapsto\mathcal E_{s,t}$ is absolutely continuous on every
closed subinterval of $[0,t)$ and, for almost every $s\in[0,t)$,
\begin{equation}\label{eq:smoothed-forward}
 \partial_s\mathcal E_{s,t}
 \leqslant c_0\eta[-\partial_t\mathcal V^c_{s,t}]
    +c_1\sqrt{\q}[-\partial_t\mathcal V^b_{s,t}]\1_{\alpha=1}
    +(1+\q)\int\mathfrak p_{s,t}^\q\mathcal R_{s,t}\dd z,
\end{equation}
where $c_0,c_1>0$ depend only on $\Theta$, independently of $\eta,\q$, and
\begin{align}\label{1217:00}
 \mathcal R_{s,t}
 :=-\1_{\alpha\in(1,2)}{\rm div}_s\mathfrak B_{s,t}
   +\int_{\R^d}\delta^{(2)}_{\Gamma_sh}
                       \mathfrak R_{s,t}(\cdot,h)\nu(\dd h).
\end{align}
Here ${\rm div}_s\mathfrak B:=(\nabla_v-s\nabla_x)\cdot\mathfrak B$ for
vector fields $\mathfrak B:\R^{2d}\to\R^d$.
\end{lemma}
\begin{proof}
The smoothness follows from Lemma~\ref{lem:intrinsic}. Fix $t>0$
and $0\leqslant a<b<t$. By Lemma~\ref{lem:kernel-derivatives}, for
each $z$ we may take $\varphi_s(y)=\mathfrak g_{s,t}(z-y)$ on $[a,b]$
in \eqref{pr:weak-identity}. Since $K_s(y,h)=C_s(y,\widehat h)+R_s(y,h)$,
by \eqref{SW1} and \eqref{eq:kernel-s} we have
\begin{equation}\label{en:forward-identity}
\begin{split}
 \mathfrak p_{b,t}-\mathfrak p_{a,t}
 &=\int_a^b\bigg[\int_{\mathbb S^{d-1}}\mathcal L_s^\theta
      (\mathfrak C^\theta_{s,t}-\tfrac\lambda2\mathfrak p_{s,t})\,\Sigma(\dd\theta)
       +\tfrac\lambda2\mathcal H_{s,t}\mathfrak p_{s,t}
       -\1_{\alpha=1}{\rm div}_s\mathfrak B_{s,t}
       +\mathcal R_{s,t}\bigg]\dd s.
\end{split}
\end{equation}
Here the minus sign in front of the divergence comes from
differentiating $\mathfrak g_{s,t}(z-y)$ in $y$. For
$0\leqslant s<t\leqslant T$ with $t-s\geqslant\varepsilon>0$, by Lemma~\ref{lem:intrinsic}, we have
\[
 \|\delta^{(2)}_{\Gamma_r h}\mathfrak g_{s,t}\|_1+
 \|\delta^{(2)}_{\Gamma_r h}\mathfrak g_{s,t}\|_\infty
 \leqslant C_{\varepsilon,T}(1\wedge|h|^2),\qquad 0\leqslant r\leqslant T.
\]
Since the measures in the convolutions have uniformly bounded
total variation,  the integrand in \eqref{en:forward-identity} is uniformly bounded in $L^1\cap L^\infty$.
Thus $s\mapsto\mathfrak p_{s,t}$ is Lipschitz on $[a,b]$ in $L^1\cap L^\infty$.
By the chain rule, it follows that
$s\mapsto\mathcal E_{s,t}$ is absolutely continuous on $[a,b]$
and, for almost every $s<t$,
\begin{align}
 \partial_s\mathcal E_{s,t}
 &=(1+\q)\int\mathfrak p_{s,t}^\q\bigg[\int_{\mathbb S^{d-1}}\mathcal L_s^\theta
   (\mathfrak C^\theta_{s,t}-\tfrac\lambda2\mathfrak p_{s,t})\,\Sigma(\dd\theta)
   +\tfrac\lambda2\mathcal H_{s,t}\mathfrak p_{s,t}
   -\1_{\alpha=1}{\rm div}_s\mathfrak B_{s,t}
                     +\mathcal R_{s,t}\bigg]\dd z\nonumber\\
 &\leqslant(1+\q)\int\mathfrak p_{s,t}^\q
 \bigg[\int_{\mathbb S^{d-1}}\mathcal L_s^\theta
   (\mathfrak C^\theta_{s,t}-\tfrac\lambda2\mathfrak p_{s,t})\,\Sigma(\dd\theta)
   -\1_{\alpha=1}{\rm div}_s\mathfrak B_{s,t}
                     +\mathcal R_{s,t}\bigg]\dd z,\label{Ds2}
\end{align}
where we have used that
\[
 \int\mathfrak p_{s,t}^\q\mathcal H_{s,t}\mathfrak p_{s,t}
 =-\frac12\int_s^t\frac{t-r}{(t-s)^2}
       \iint\delta^{(1)}_{\Gamma_rh}\mathfrak p_{s,t}^\q\,
             \delta^{(1)}_{\Gamma_rh}\mathfrak p_{s,t}
                    \nu(\dd h)\dd z\dd r\leqslant0.
\]
By \eqref{MM1} and the above bounds on $\mathfrak g_{s,t}$, the pairs
$(\mathfrak p_{s,t},\mathfrak C^\theta_{s,t})$ satisfy the assumptions of
Lemma~\ref{Le23} uniformly in $\theta$. Thus, for any $r>0$,
\begin{equation}\label{Ds4}
\begin{split}
\int\mathfrak p_{s,t}^\q\int_{\mathbb S^{d-1}}\mathcal L_s^\theta
        (\mathfrak C^\theta_{s,t}-\tfrac\lambda2\mathfrak p_{s,t})\,\Sigma(\dd\theta)\dd z
\leqslant\frac{C_*\eta}{\lambda r}
      \int_{r/4}^r\!\int_{\mathbb S^{d-1}}\mathcal W_{s+u}^{(\q,\alpha)}
           (\mathfrak p_{s,t},\mathfrak C^\theta_{s,t})\,\Sigma(\dd\theta)\dd u .
\end{split}
\end{equation}
For $\alpha=1$, applying Lemma~\ref{Le27} with $(f,b)=(\mathfrak p_{s,t},-\mathfrak B_{s,t})$, we get
\begin{align}\label{Ds5}
 -\int\mathfrak p_{s,t}^\q{\rm div}_s\mathfrak B_{s,t}
 \leqslant\frac{3\sqrt2\,\|Q\|\sqrt\q}{r}
       \sum_{i=1}^d\int_{r/4}^r
          \mathcal W_{s+u}^{(\q,1)}
                    (\mathfrak p_{s,t},\mathfrak B^i_{s,t})\dd u.
\end{align}
Here we used $\mathcal W^{(\q,1)}_a(f,-g)=\mathcal W^{(\q,1)}_a(f,g)$
by \eqref{En1} and \eqref{DD1}.

Next fix $s$. For $F=\mathfrak C^\theta$ or $F=\mathfrak B^i$, differentiating
only the kernel in the convolution, by \eqref{eq:kernel-r} we get
\[
 \partial_t(\mathfrak p_{s,t},F_{s,t})
 =\frac\lambda2\int_s^t\frac{r-s}{(t-s)^2}
            \mathcal L_r^{(\alpha)}(\mathfrak p_{s,t},F_{s,t})\dd r,
\]
which holds in $L^1\cap L^\infty$. By \eqref{MM1} and the preceding chain rule,
\begin{align*}
 \partial_t\int\Phi_\q(\mathfrak p_{s,t},F_{s,t})
 &=\int\nabla\Phi_\q(\mathfrak p_{s,t},F_{s,t})\cdot
                     \partial_t(\mathfrak p_{s,t},F_{s,t})\\
                     &=\frac{\lambda}{2}\int\nabla\Phi_\q(\mathfrak p_{s,t},F_{s,t})\cdot
                     \int_s^t\frac{r-s}{(t-s)^2}
           \mathcal L_r^{(\alpha)}(\mathfrak p_{s,t},F_{s,t})\dd r.
\end{align*}
By \eqref{DD1} and Fubini's theorem, we have
\begin{equation}\label{en:length-dissipation}
\begin{split}
 -\partial_t\mathcal V^c_{s,t}
 &=\frac\lambda2\int_s^t\frac{r-s}{(t-s)^2}\int_{\mathbb S^{d-1}}
       \mathcal W_r^{(\q,\alpha)}(\mathfrak p_{s,t},\mathfrak C^\theta_{s,t})
                          \Sigma(\dd\theta)\dd r,\\
 -\partial_t\mathcal V^b_{s,t}
 &=\frac\lambda2\sum_{i=1}^d\int_s^t\frac{r-s}{(t-s)^2}
       \mathcal W_r^{(\q,\alpha)}(\mathfrak p_{s,t},\mathfrak B^i_{s,t})\dd r .
\end{split}
\end{equation}
Both derivatives are continuous in $t>s$ for fixed $s$. By
\eqref{en:W-identity}, putting $a=t-s$, we have
\begin{align*}
 -\partial_t\mathcal V^c_{s,t}
 &\geqslant\frac{\lambda}{8a}\int_{a/4}^a\!\int_{\mathbb S^{d-1}}
       \mathcal W_{s+u}^{(\q,\alpha)}(\mathfrak p_{s,t},\mathfrak C^\theta_{s,t})
                         \Sigma(\dd\theta)\dd u,\\
 -\partial_t\mathcal V^b_{s,t}
 &\geqslant\frac{\lambda}{8a}\sum_{i=1}^d\int_{a/4}^a
       \mathcal W_{s+u}^{(\q,\alpha)}(\mathfrak p_{s,t},\mathfrak B^i_{s,t})\dd u .
\end{align*}
Taking $r=a$ in \eqref{Ds4} and \eqref{Ds5} and substituting
these bounds in \eqref{Ds2}, we obtain \eqref{eq:smoothed-forward}
with
\[
 c_0=\frac43\frac{C_*}{\lambda a}\frac{8a}{\lambda}
     =\frac{32C_*}{3\lambda^2},\qquad
 c_1=\frac{32\sqrt2\,\|Q\|}{\lambda},
\]
where we have used $1+\q\leqslant4/3$.
\end{proof}

It remains to estimate $\mathcal R_{s,t}$. In particular, the weight in
\eqref{main:weighted-bound} gives an integrable singularity as
$t\downarrow s$.
\begin{lemma}\label{lem:remainder}
Under Assumption~\ref{main:weighted}, there is a constant
$C=C(\Theta)>0$ such that, for almost every $s$ and every $t>s$,
\begin{equation}\label{en:weighted-remainder}
 \|\mathcal R_{s,t}\|_1
 \leqslant C\left[\1_{\alpha\in(1,2)}(t-s)^{-1/\alpha}
             +(t-s)^{-(\alpha-\beta)/\alpha}+1\right],
\end{equation}
where $\mathcal R_{s,t}$ is defined in \eqref{1217:00}.
\end{lemma}
\begin{proof}
Since $\delta^{(2)}_{\Gamma_sh}$ commutes with the convolution, by \eqref{ker:aligned-shift}, we have
\begin{align*}
 \|\delta^{(2)}_{\Gamma_sh}\mathfrak R_{s,t}(\cdot,h)\|_1
 &\leqslant\|\delta^{(2)}_{\Gamma_sh}\mathfrak g_{s,t}\|_1
                    \|R_s(\cdot,h)\mu_s\|_{\mathrm{TV}}\\
 &\lesssim\min\{1,|h|^2(t-s)^{-2/\alpha}\}
                    \|R_s(\cdot,h)\mu_s\|_{\mathrm{TV}}\\
 &\lesssim|h|^{\alpha-\beta}(t-s)^{\beta/\alpha-1}
                    \|R_s(\cdot,h)\mu_s\|_{\mathrm{TV}}.
\end{align*}
In view of \eqref{en5}, we also have
\begin{align*}
   \|\delta^{(2)}_{\Gamma_sh}\mathfrak R_{s,t}(\cdot,h)\|_1\leqslant\|\delta^{(2)}_{\Gamma_sh}\mathfrak g_{s,t}\|_1
                    \|R_s(\cdot,h)\mu_s\|_{\mathrm{TV}}\leqslant 2(\Lambda-\lambda).
\end{align*}
Hence, by \eqref{en:weighted-mark},
\begin{align}\label{Df8}
 \int_{\R^d}\|\delta^{(2)}_{\Gamma_sh}\mathfrak R_{s,t}(\cdot,h)\|_1\nu(\dd h)
 &\leqslant C M_\kappa(t-s)^{-(\alpha-\beta)/\alpha}
                  +2(\Lambda-\lambda)\nu(B_1^c).
\end{align}
Moreover, by \eqref{ker:sup} and \eqref{en:weighted-mark}, we also have
\begin{align}\label{Df9}
 \|{\rm div}_s\mathfrak B_{s,t}\|_1
 &\leqslant\|(\nabla_v-s\nabla_x)\mathfrak g_{s,t}\|_1
                           \|B_s\mu_s\|_{\mathrm{TV}}\leqslant M_b(t-s)^{-1/\alpha}\|\nabla_v\mathfrak g_{0,1}\|_1.
\end{align}
Combining \eqref{Df8} and \eqref{Df9}, we have
\eqref{en:weighted-remainder} and complete the proof.
\end{proof}

We can now integrate \eqref{eq:smoothed-forward} over a triangle
in the $(s,t)$-plane. The boundary terms on $t=s+\varepsilon$ will
be controlled by the same integral of $\mathcal E_{s,s+\varepsilon}$.
\begin{proof}[Proof of Theorem~\ref{main:krylov}]
First fix $c_0,c_1$ as in Lemma~\ref{lem:regularity}.
Choose
\[
 0<\eta\leqslant\frac{3\lambda^2}{128C_*(1+\Lambda^2)M_\Sigma},
 \quad\text{so that}\quad c_0(1+\Lambda^2)M_\Sigma\eta\leqslant\frac14.
\]
Next take
$0<\q<q_\eta$ so small that
\begin{equation}\label{en:q-choice}
 c_1(d+M_b^2)\sqrt\q\,\1_{\alpha=1}\leqslant\tfrac14,
 \quad
 \chi\q<\min\left\{\tfrac\beta\alpha,
             1-\tfrac{\1_{\alpha\in(1,2)}}{\alpha}\right\}.
\end{equation}
Since $q_\eta$ depends only on $\eta,d,\Lambda$, this choice of $\q$
depends only on $\Theta$. Fix $0<\varepsilon<T$.
Integrating \eqref{eq:smoothed-forward}
first in $s$ over $[0,t-\varepsilon]$ and then in $t$ over
$[\varepsilon,T]$, we obtain
\begin{align}\label{Ds7}
\begin{split}
 \int_\varepsilon^T(\mathcal E_{t-\varepsilon,t}-\mathcal E_{0,t})\dd t
 &\leqslant-c_0\eta\int_\varepsilon^T\!\int_0^{t-\varepsilon}
                       \partial_t\mathcal V^c_{s,t}\dd s\dd t
                       -c_1\sqrt\q\,\1_{\alpha=1}\int_\varepsilon^T\!\int_0^{t-\varepsilon}
                       \partial_t\mathcal V^b_{s,t}\dd s\dd t\\
 &\quad+(1+\q)\int_\varepsilon^T\!\int_0^{t-\varepsilon}\!\int
                  \mathfrak p_{s,t}^\q\mathcal R_{s,t}\dd z\dd s\dd t.
\end{split}
\end{align}
By Fubini's theorem and \eqref{en:budget}, we have
\[
 -\int_\varepsilon^T\!\int_0^{t-\varepsilon}
                      \partial_t\mathcal V^c_{s,t}\dd s\dd t
 =\int_0^{T-\varepsilon}
       [\mathcal V^c_{s,s+\varepsilon}-\mathcal V^c_{s,T}]\dd s
 \leqslant(1+\Lambda^2)M_\Sigma\int_0^{T-\varepsilon}\mathcal E_{s,s+\varepsilon}\dd s
\]
and
\[
 -\int_\varepsilon^T\!\int_0^{t-\varepsilon}
                      \partial_t\mathcal V^b_{s,t}\dd s\dd t
 =\int_0^{T-\varepsilon}
       [\mathcal V^b_{s,s+\varepsilon}-\mathcal V^b_{s,T}]\dd s
 \leqslant(d+M_b^2)\int_0^{T-\varepsilon}\mathcal E_{s,s+\varepsilon}\dd s.
\]
Since $\int_\varepsilon^T\mathcal E_{t-\varepsilon,t}\dd t
=\int_0^{T-\varepsilon}\mathcal E_{s,s+\varepsilon}\dd s$, the first
two terms on the right-hand side of \eqref{Ds7} are together bounded
above by $\tfrac12\int_0^{T-\varepsilon}\mathcal E_{s,s+\varepsilon}\dd s$.
Absorbing this term on the left, we get
\begin{align*}
 \int_0^{T-\varepsilon}\mathcal E_{s,s+\varepsilon}\dd s
 &\leqslant 2\int_\varepsilon^T\mathcal E_{0,t}\dd t+2(1+\q)\int_\varepsilon^T\!\int_0^{t-\varepsilon}
               \|\mathfrak p_{s,t}\|_\infty^\q\|\mathcal R_{s,t}\|_1\dd s\dd t.
 \end{align*}
Note that by \eqref{1217:01} and \eqref{en:weighted-remainder},
 \begin{align*}
     &\int_\varepsilon^T\!\int_0^{t-\varepsilon}
               \|\mathfrak p_{s,t}\|_\infty^\q\|\mathcal R_{s,t}\|_1\dd s\dd t\\
               &\quad\lesssim \int_\varepsilon^T\!\int_0^{t-\varepsilon}
               (t-s)^{-\chi\q}
           \left[\1_{\alpha\in(1,2)}(t-s)^{-1/\alpha}
                         +(t-s)^{-(\alpha-\beta)/\alpha}+1\right]
               \dd s\dd t\\
               &\quad\leqslant\int_0^T(T-r)r^{-\chi\q}
           \left[\1_{\alpha\in(1,2)}r^{-1/\alpha}
                         +r^{-(\alpha-\beta)/\alpha}+1\right]\dd r.
 \end{align*}
Since the above integral is finite by \eqref{en:q-choice}, we arrive at
 \begin{align*}
 \int_0^{T-\varepsilon}\mathcal E_{s,s+\varepsilon}\dd s  \leqslant 2\int_0^T\mathcal E_{0,t}\dd t +C_{T,\Theta}.
\end{align*}
Moreover, since $\mathfrak p_{0,t}$ has mass one, by \eqref{1217:01} again, we have
\[
 \int_0^T\mathcal E_{0,t}\dd t
 \leqslant\int_0^T\|\mathfrak g_{0,t}\|_\infty^\q\dd t
 =\|\mathfrak g_{0,1}\|_\infty^\q
                    \frac{T^{1-\chi\q}}{1-\chi\q}.
\]
Thus there is a constant $C=C(T,\Theta)>0$, independent of $\varepsilon$,
such that
\begin{align}\label{ds2}
 \int_0^{T-\varepsilon}\!\!\!\int
                  \mathfrak p_{s,s+\varepsilon}^{1+\q}\dd z\dd s\leqslant C.
\end{align}
Let $f\in C_c((0,T)\times\R^{2d})$. Taking $L$ in \eqref{Df10}
independent of $\mathsf Z$ on a product space, we have, for each
$0<t<T$,
\[
 \int f(t,z)\mathfrak p_{t,t+\varepsilon}(z)\dd z
 =\E f(t,\mathsf Z_t+G_{t,t+\varepsilon})
 \longrightarrow \E f(t,\mathsf Z_t),
\]
since $G_{t,t+\varepsilon}$ tends to zero in probability by
Lemma~\ref{Le31} and $f$ is bounded and continuous. By dominated
convergence in $t$, H\"older's inequality with $p=(1+q)/q$ and
\eqref{ds2}, we obtain
\begin{align*}
 \left|\E\int_0^T f(t,\mathsf Z_t)\dd t\right|
 &=\lim_{\varepsilon\downarrow0}\left|
    \int_0^{T-\varepsilon}\!\!\!\int f(t,z)
                         \mathfrak p_{t,t+\varepsilon}(z)\dd z\dd t\right|
\leqslant C\|f\|_{L^p((0,T)\times\R^{2d})}.
\end{align*}
Applying this estimate to $(t,x,v)\mapsto f(t,x+tv,v)$, whose
$L^p$ norm is unchanged, we obtain the same bound for the
occupation measure
\[
 \Pi_T(\dd t,\dd z):=\Law(\mathsf X_t,\mathsf V_t)(\dd z)\dd t
 \quad\text{on }(0,T)\times\R^{2d}.
\]
By density and $L^p$-duality, there is a nonnegative function
$\rho\in L^{1+q}((0,T)\times\R^{2d})$ with $\|\rho\|_{1+q}\leqslant C$
such that $\int f\dd\Pi_T=\int_0^T\!\int f(t,z)\rho_t(z)\dd z\dd t$
for all such $f$. By uniqueness of Radon measures,
$\Pi_T(\dd t,\dd z)=\rho_t(z)\dd z\dd t$. This gives
\eqref{main:Krylov} for every nonnegative Borel function $f$.
By uniqueness of disintegration, for almost every $t\in(0,T)$,
$\Law(\mathsf X_t,\mathsf V_t)(\dd z)=\rho_t(z)\dd z$.
Taking $T$ successively through the positive integers and using
uniqueness of the densities on overlaps, we obtain \eqref{main:density}
for all $T>0$.
\end{proof}

\section{Existence of weak solutions for kinetic SDEs with rough jump kernels}\label{sec:SDE}

We now apply Theorem~\ref{main:krylov} to kinetic SDEs with
measurable coefficients. We keep the notation of
Section~\ref{sec:intro} for the parameters in $\Theta$ and assume
\eqref{main:nu} and \eqref{main:spectral} throughout this section.
Consider the following SDE
\begin{equation}\label{SDE1}
\left\{
\begin{aligned}
 \dd X_t&=V_t\dd t,\quad Z_t:=(X_t,V_t)\in\R^{2d},\\
 \dd V_t&=\1_{\alpha\in[1,2)}b_t(Z_t)\dd t+
 \int_{\R^d}\!\!\int_{\R_+}
   \ind_{(0,\kappa_t(Z_{t-},h)]}(\zeta)h\,
                    \widetilde N(\dd t,\dd h,\dd\zeta),
\end{aligned}
\right.
\end{equation}
where $b:\R_+\times\R^{2d}\to\R^d$ and
$\kappa:\R_+\times\R^{2d}\times(\R^d\setminus\{0\})\to\R_+$
are Borel measurable and satisfy
\begin{align}\label{Con4}
 |b_t(z)|\leqslant M_b,\quad
 \lambda\leqslant\kappa_t(z,h)\leqslant\Lambda,\quad
 \kappa_t(z,h)=\kappa_t(z,-h).
\end{align}
Suppose also that for some $\beta\in(0,\alpha)$ and $M_\kappa<\infty$,
there is a Borel function
$c:\R_+\times\R^{2d}\times\mathbb S^{d-1}\to[\lambda,\Lambda]$
such that, for almost every $t$ and all $z\in\R^{2d}$,
\begin{align}\label{Con5}
 \int_{B_1\setminus\{0\}}|h|^{\alpha-\beta}
       |\kappa_t(z,h)-c_t(z,\widehat h)|\nu(\dd h)\leqslant M_\kappa.
\end{align}
Note that the generator of \eqref{SDE1} is given by
\[
 \mathscr L^{b,\kappa}_s f(z)
 =v\cdot\nabla_xf(z)+\1_{\alpha\in[1,2)}b_s(z)\cdot\nabla_vf(z)
  +\int_{\R^d}\delta_{\Gamma_0h}^{(2)}f(z)
                      \kappa_s(z,h)\nu(\dd h),
\]
where $f\in C_c^2(\R^{2d})$ and $\Gamma_0h=(0,h)$. 

We first recall the notions of weak and martingale solutions.
\begin{definition}[Weak solutions]\label{Def1}
Let $\mathfrak F:=(\Omega,\mathcal F,(\mathcal F_t)_{t\geqslant0},\PP)$
be a filtered probability space satisfying the usual conditions.
Let $Z=(X,V)$ be an adapted c\`adl\`ag process and
$N(\dd t,\dd h,\dd\zeta)$ an $(\mathcal F_t)$-Poisson random measure
with compensator $\dd t\,\nu(\dd h)\dd\zeta$.
We call $(Z,N,\mathfrak F)$ a weak solution of \eqref{SDE1} if,
almost surely, for all $t\geqslant0$,
\begin{equation}\label{SDE11}
\left\{
\begin{aligned}
 X_t&=X_0+\int_0^tV_s\dd s,\\
 V_t&=V_0+\1_{\alpha\in[1,2)}\int_0^tb_s(Z_s)\dd s+
 \int_0^t\!\!\int_{\R^d}\!\!\int_{\R_+}
  \ind_{(0,\kappa_s(Z_{s-},h)]}(\zeta)h\,
                  \widetilde N(\dd s,\dd h,\dd\zeta).
\end{aligned}
\right.
\end{equation}
The initial distribution of the solution is the law of $Z_0$.
\end{definition}

Let $\mathbb D:=\mathbb D_{\R^{2d}}([0,\infty))$ be the space of
c\`adl\`ag paths equipped with the Skorokhod topology and
let $w_t(\omega)=\omega(t)$ be the canonical process. Denote by
$\mathcal B(\mathbb D)$ the Borel $\sigma$-field of $\mathbb D$ and
by $\mathcal B_t(\mathbb D)=\sigma(w_r:0\leqslant r\leqslant t)$
the natural filtration. Write $\mathcal P(\R^{2d})$ for the set
of Borel probability measures on $\R^{2d}$.
\begin{definition}[Martingale solutions]\label{Def2}
A probability measure $\mathbf P$ on $\mathbb D$ is a martingale
solution of \eqref{SDE1} with initial distribution
$\mu\in\mathcal P(\R^{2d})$ if $\mathbf P\circ w_0^{-1}=\mu$ and,
for every $f\in C_c^2(\R^{2d})$,
\begin{align}\label{Mar1}
f(w_t)-f(w_0)-\int_0^t\mathscr L^{b,\kappa}_s f(w_s)\dd s
\end{align}
is a $\mathcal B_t(\mathbb D)$-martingale under $\mathbf P$.
\end{definition}

By It\^o's formula, the law of any weak solution is a martingale
solution. We shall first construct a martingale solution by
approximation and then recover a weak solution.
\begin{theorem}\label{Th52}
Under \eqref{Con4} and \eqref{Con5}, for every
$\mu\in\mathcal P(\R^{2d})$ there is a weak solution
$(Z,N,\mathfrak F)$ of \eqref{SDE1} in the sense of
Definition~\ref{Def1}, with initial distribution $\mu$.
\end{theorem}
\begin{proof}
\noindent{\bf Step 1.} We first construct the approximating processes.
Let $\rho\in C_c^\infty(\R^{2d})$ be a probability density
and put $\rho_n(z)=n^{2d}\rho(nz)$. Taking convolutions only in $z$,
we set
\[
 b^n_t=b_t*\rho_n,\quad
 c^n_t(\cdot,\theta)=c_t(\cdot,\theta)*\rho_n,\quad
 \kappa^n_t(\cdot,h)=\kappa_t(\cdot,h)*\rho_n.
\]
Then \eqref{Con4} holds for $b^n,\kappa^n$ with the same constants
and $\lambda\leqslant c^n\leqslant\Lambda$. Moreover, by \eqref{Con5}, 
we also have for almost every $t$ and all $z\in\R^{2d}$,
\begin{align}\label{Con54}
 \int_{B_1\setminus\{0\}}|h|^{\alpha-\beta}
 |\kappa^n_t(z,h)-c^n_t(z,\widehat h)|\nu(\dd h)
 \leqslant M_\kappa .
\end{align}
For $\eps\in(0,1)$, let $\pi_\eps(s)=j\eps$ for
$j\eps<s\leqslant(j+1)\eps$, $j=0,1,\ldots$, and $\pi_\eps(0)=0$.
On a filtered probability space take $Z_0$ with law $\mu$ and an
independent Poisson random measure $N$ as in Definition~\ref{Def1},
with the usual augmentation of the filtration generated by $Z_0$
and $N$. Define $Z^{n,\eps}=(X^{n,\eps},V^{n,\eps})$ by
\eqref{SDE11} with initial value $Z_0$ and with $b_s(Z_s)$ and
$\kappa_s(Z_{s-},h)$ replaced by
\[
 b^n_s(Z^{n,\eps}_{\pi_\eps(s)}),\quad
 \kappa^n_s(Z^{n,\eps}_{\pi_\eps(s)},h),
\]
respectively. On $(j\eps,(j+1)\eps]$ the integrands in the
velocity equation are determined by $Z^{n,\eps}_{j\eps}$. We can
therefore construct $V^{n,\eps}$ and then $X^{n,\eps}$ successively
on these intervals. In particular, $s\mapsto Z^{n,\eps}_{\pi_\eps(s)}$
is predictable. Taking $c^n_s(Z^{n,\eps}_{\pi_\eps(s)},\theta)$ as the predictable
field in Assumption~\ref{main:weighted}, we see from \eqref{Con54}
that \eqref{main:weighted-bound} holds
uniformly in $n,\eps$. Thus, with $p=(1+\q)/\q$ as in
Theorem~\ref{main:krylov}, for any $T>0$ and any nonnegative
Borel function $g$,
\begin{align}\label{DK:uniform}
 \sup_{n,\eps}\E\left[\int_0^T g(s,Z^{n,\eps}_s)\dd s\right]
 \leqslant C_{T,p,\Theta}\|g\|_{L^p((0,T)\times\R^{2d})}.
\end{align}

\smallskip
\noindent{\bf Step 2.} We prove tightness and choose the mesh
size. Fix $T>0$ and $\gamma\in(0,\alpha\wedge1)$. For any
stopping time $\tau\leqslant T$ and $r\geqslant0$, we have
\[
 |V^{n,\eps}_{\tau+r}-V^{n,\eps}_\tau|
 \leqslant M_b r+|I_1(r)|+I_2(r),
\]
where
\begin{align*}
 I_1(r)&:=\int_\tau^{\tau+r}\!\!\!\int_{B_1}\!\int_{\R_+}
  \ind_{(0,\kappa^n_s(Z^{n,\eps}_{\pi_\eps(s)},h)]}(\zeta)h\,
                  \widetilde N(\dd s,\dd h,\dd\zeta),\\
 I_2(r)&:=\int_\tau^{\tau+r}\!\!\!\int_{B^c_1}\!\int_{\R_+}
  \ind_{(0,\Lambda]}(\zeta)|h|\,N(\dd s,\dd h,\dd\zeta).
\end{align*}
By Doob's maximal inequality and the isometry for
the compensated Poisson integral, we have for every $\ell>0$,
\begin{align*}
 \E\sup_{r\leqslant\ell}|I_1(r)|^2
 &\leqslant4\E\int_\tau^{\tau+\ell}\!\!\!\int_{B_1}
     \kappa_s^n(Z^{n,\eps}_{\pi_\eps(s)},h)|h|^2\nu(\dd h)\dd s
 \leqslant4\Lambda\ell\int_{B_1}|h|^2\nu(\dd h).
\end{align*}
Since $\gamma<1\wedge\alpha$, by subadditivity of
$r\mapsto r^\gamma$ on $\R_+$ and the compensation formula, we have
\[
 \E\sup_{r\leqslant\ell}I_2(r)^\gamma
 \leqslant\Lambda\ell\int_{B_1^c}|h|^\gamma\nu(\dd h)<\infty.
\]
It follows that, for $0<\ell\leqslant T+1$,
\[
 \sup_{n,\eps,\,\tau\leqslant T}\E\sup_{r\leqslant\ell}
 |V^{n,\eps}_{\tau+r}-V^{n,\eps}_\tau|^\gamma
 \leqslant C(\ell^\gamma+\ell^{\gamma/2}+\ell)
 \leqslant C_T\ell^{\gamma/2}.
\]
In particular, taking $\tau=0$ and $\ell=T+1$, we have
\[
 \sup_{n,\eps}\E\big[(H^{n,\eps}_T)^\gamma\big]<\infty,\qquad
 H^{n,\eps}_T:=\sup_{s\leqslant T+1}|V^{n,\eps}_s-V_0|.
\]
For $0<\ell\leqslant1$, we have
\[
 \sup_{r\leqslant\ell}|X^{n,\eps}_{\tau+r}-X^{n,\eps}_\tau|
 \leqslant\ell\big(|V_0|+H^{n,\eps}_T\big).
\]
Thus, using $1\wedge a\leqslant a^\gamma$ for $a\geqslant0$, we obtain
\begin{equation}\label{DK:increment}
 \sup_{n,\eps,\,\tau\leqslant T}
 \E\sup_{r\leqslant\ell}
 \big(1\wedge|Z^{n,\eps}_{\tau+r}-Z^{n,\eps}_\tau|\big)
 \leqslant C_T\ell^{\gamma/2}+\E(1\wedge (\ell|V_0|)).
\end{equation}
The right-hand side tends to zero as $\ell\downarrow0$ by dominated
convergence. 
By Aldous' criterion, the laws of $Z^{n,\eps}$ are tight on $\mathbb D$.
Taking $T=n$, $\tau=\pi_\eps(s)$ and $\ell=\eps$ in
\eqref{DK:increment}, for each $n\geqslant2$ we may choose
$\eps_n\in(0,1/n)$ so that, writing $Z^n=Z^{n,\eps_n}$,
\begin{equation}\label{DK:mesh}
 \sup_{s\in[0,n]}\E\left(1\wedge|Z^n_s-Z^n_{\pi_{\eps_n}(s)}|\right)
 \leqslant\frac1{n(1+\|\nabla\rho_n\|_1)}.
\end{equation}
Let $\mathbf P_n$ be the law of $Z^n$ on $\mathbb D$. Passing
to a subsequence, still denoted by $n$, we may assume that
$\mathbf P_n$ converges weakly to some $\mathbf P$ on $\mathbb D$.
Since evaluation at zero is continuous, $\mathbf P\circ w_0^{-1}=\mu$.
For $g\in C_c((0,T)\times\R^{2d})$, the map
$w\mapsto\int_0^T|g(s,w_s)|\dd s$ is bounded and continuous on
$\mathbb D$. Indeed, convergence in $\mathbb D$ implies convergence
at all continuity points of the limiting path, and the assertion
follows by dominated convergence. Hence \eqref{DK:uniform}
holds for $\mathbf P$ and $|g|$. By $L^p$-duality and uniqueness of
measures, the occupation measure of $\mathbf P$ has an $L^{1+\q}$
density, and for all Borel functions $g$,
\begin{align}\label{Kry8}
 \E^{\mathbf P}\left[\int_0^T|g(s,w_s)|\dd s\right]
 \leqslant C_{T,p,\Theta}\|g\|_{L^p((0,T)\times\R^{2d})}.
\end{align}
\noindent{\bf Step 3.} We show that $\mathbf P$ is a martingale
solution. Fix $f\in C_c^2(\R^{2d})$ and write
\[
 F_n(r,z)=\mathscr L^{b^n,\kappa^n}_r f(z),\quad
 F(r,z)=\mathscr L^{b,\kappa}_r f(z).
\]
Since $|\delta^{(2)}_{\Gamma_0h}f|\leqslant C_f(1\wedge|h|^2)$
and $v\cdot\nabla_xf$ is bounded, we have
\begin{align}\label{Dk2}
 \sup_{n,r}\|F_n(r,\cdot)\|_\infty+
 \sup_r\|F(r,\cdot)\|_\infty\leqslant M_f<\infty .
\end{align}
Let $\mathcal T$ consist of zero and all $r>0$ at which $w$ is
continuous $\mathbf P$-almost surely. Since each path has at most
countably many discontinuities, $\mathcal T$ has full Lebesgue
measure by Fubini's theorem. Fix $s,t\in\mathcal T$ with $s<t$.
Let $G_s$ be a bounded continuous function of
$w_{r_1},\ldots,w_{r_m}$, where $r_i\in\mathcal T\cap[0,s]$.
For $z=(x,v)$ and $y\in\R^{2d}$, put
\begin{align*}
 A_n(r,z;y)
 &:=v\cdot\nabla_xf(z)+\1_{\alpha\in[1,2)}b^n_r(y)\cdot\nabla_v f(z)
 +\int_{\R^d}\delta^{(2)}_{\Gamma_0h}f(z)
                       \kappa^n_r(y,h)\nu(\dd h).
\end{align*}
Thus $F_n(r,z)=A_n(r,z;z)$. In the equation for $Z^n$ only the
spatial arguments of $b^n_r$ and $\kappa^n_r$ are frozen. Hence,
by It\^o's formula, we have
\[
 \E^{\mathbf P_n}\left[G_s\left(f(w_t)-f(w_s)
          -\int_s^t A_n(r,w_r;w_{\pi_{\eps_n}(r)})\dd r\right)\right]=0.
\]
Note that by \eqref{Con4} and the definition of the convolutions,
\begin{align*}
 &|b^n_r(y)-b^n_r(z)|+
 \sup_{h\ne0}|\kappa^n_r(y,h)-\kappa^n_r(z,h)|
 \leqslant (M_b+\Lambda)
           \big(2\wedge(\|\nabla\rho_n\|_1|y-z|)\big).
\end{align*}
Using again the bound on $\delta^{(2)}_{\Gamma_0h}f$, we obtain
\[
 |A_n(r,z;y)-F_n(r,z)|
 \leqslant C_f(1+\|\nabla\rho_n\|_1)(1\wedge|y-z|).
\]
Consequently, by \eqref{DK:mesh}, for $n\geqslant t$,
\begin{align*}
 &\left|\E^{\mathbf P_n}\left[G_s\left(f(w_t)-f(w_s)
              -\int_s^t F_n(r,w_r)\dd r\right)\right]\right|\\
 &\qquad\leqslant C_f\|G_s\|_\infty(1+\|\nabla\rho_n\|_1)
       \E^{\mathbf P_n}\int_s^t
          (1\wedge|w_r-w_{\pi_{\eps_n}(r)}|)\dd r\\
 &\qquad\leqslant C_f\|G_s\|_\infty(t-s)/n
 \longrightarrow0.
\end{align*}
By the choice of $\mathcal T$, the bounded functional
$G_s(f(w_t)-f(w_s))$ is continuous at $\mathbf P$-almost every
path. Its expectation under $\mathbf P_n$ therefore converges to
that under $\mathbf P$. It remains to show that
\begin{align}\label{Dk1}
\lim_{n\to\infty}\E^{\mathbf P_n}
 \left[G_s\int_s^t F_n(r,w_r)\dd r\right]
 =\E^{\mathbf P}\left[G_s\int_s^t F(r,w_r)\dd r\right].
\end{align}
Fix $n_0\geqslant1$. For each $r$, $F_{n_0}(r,\cdot)$ is continuous
by dominated convergence in the jump integral. By \eqref{Dk2}
and the same argument as for \eqref{Kry8},
$w\mapsto\int_s^t F_{n_0}(r,w_r)\dd r$ is bounded and continuous
on $\mathbb D$. Since $G_s$ is continuous at $\mathbf P$-almost
every path, we obtain
\begin{align}\label{DQ3}
\lim_{n\to\infty}\E^{\mathbf P_n}
 \left[G_s\int_s^t F_{n_0}(r,w_r)\dd r\right]
 =\E^{\mathbf P}\left[G_s\int_s^t F_{n_0}(r,w_r)\dd r\right].
\end{align}
On the other hand, note that
\[
 |F_n(r,z)-F(r,z)|
 \leqslant 2M_b|\nabla_v f(z)|
   +2\Lambda\int_{\R^d}|\delta^{(2)}_{\Gamma_0h}f(z)|\nu(\dd h).
\]
Since $f\in C^2_c(\R^{2d})$, by Taylor's formula we have
\[
 \|\delta^{(2)}_{\Gamma_0h}f\|_p
 \leqslant\min\left\{2\|f\|_p,\tfrac12|h|^2\|\nabla_v^2 f\|_p\right\}.
\]
Thus by dominated convergence, we have for each $T\geqslant t$,
\begin{align}\label{DQ1}
 \lim_{n\to\infty}\|F_n-F\|_{L^p((0,T)\times\R^{2d})}=0.
\end{align}
Putting $\mathscr P=\{\mathbf P_n:n\geqslant1\}\cup\{\mathbf P\}$,
we deduce from \eqref{DK:uniform}, \eqref{Kry8} and \eqref{DQ1} that
\begin{equation}\label{DQ2}
\lim_{n\to\infty}\sup_{\mathbf Q\in\mathscr P}
 \E^{\mathbf Q}\left[\int_0^T |F_n-F|(r,w_r)\dd r\right]=0.
\end{equation}
This together with \eqref{DQ3} yields \eqref{Dk1}.
We have thus proved the martingale identity for times in
$\mathcal T$. Approximating the finitely many times from the right
by points of $\mathcal T$ in the same order, we obtain the identity
for arbitrary times by right continuity, \eqref{Dk2} and bounded
convergence. A monotone class argument extends it to all bounded
$\mathcal B_s(\mathbb D)$-measurable $G_s$. This proves that
$\mathbf P$ is a martingale solution in the sense of
Definition~\ref{Def2}.
Finally, by the martingale-problem representation theorem
\cite[Theorem~2.3 and Section~4]{Kurtz}, we conclude the existence of weak solution in the sense of Definition \ref{Def1}.
\end{proof}

We now derive a kinetic analogue of \eqref{ABP1} for classical
subsolutions. By Theorem~\ref{Th52} we can start a weak solution
at any prescribed time and point. By Theorem~\ref{main:krylov}
the solution spends zero time in any given space-time set of
Lebesgue measure zero.
\begin{corollary}\label{cor:abp}
Assume \eqref{Con4} and \eqref{Con5}. Let $T>0$ and let
$0\leqslant f\in L^p((0,T)\times\R^{2d})$, where $p$ is as in
Theorem~\ref{main:krylov}. Suppose that
$u\in C_b^{1,2}([0,T]\times\R^{2d})$ satisfies
\[
 \p_t u+\mathscr L^{b,\kappa}_t u\geqslant -f
 \quad \mbox{a.e.\ on }(0,T)\times\R^{2d},\quad u(T,\cdot)=0.
\]
Then there is a constant $C_T=C(T,p,\Theta)$ such that for $u^+:=\max\{u,0\}$,
\[
 \|u^+\|_{L^\infty((0,T)\times\R^{2d})}\leqslant C_T
 \|f\|_{L^p((0,T)\times\R^{2d})}.
\]
\end{corollary}
\begin{proof}
Fix a nonnegative Borel version of $f$. Let $t\in[0,T)$ and
$z\in\R^{2d}$.
By Theorem~\ref{Th52} applied to the time-shifted coefficients, there
is a weak solution $Z_{t,s}=(X_{t,s},V_{t,s})$ of
\eqref{SDE1}, $s\geqslant t$, with $Z_{t,t}=z$.
By \eqref{Con5} and Fubini's theorem, the random field
$c_s(Z_{t,s-},\theta)$ satisfies the condition in
Assumption~\ref{main:weighted} with intensity
$\kappa_s(Z_{t,s-},h)$. Applying Theorem~\ref{main:krylov} to the
time-shifted process on an interval of length $T$ and extending $f$
by zero after $T$, we obtain
\[
 \E\left[\int_t^T f(s,Z_{t,s})\dd s\right]
 \leqslant C_T\|f\|_{L^p((t,T)\times\R^{2d})},
\]
where $C_T$ is independent of $t$ and $z$.
In particular, the process spends zero Lebesgue time in the
exceptional set of the differential inequality, almost surely.
For $R>|z|$, set
$$
\tau_R:=\inf\{s\geqslant t:|Z_{t,s}|\geqslant R\}\wedge T.
$$
Since $|u(s,z+\Gamma_0 h)-u(s,z)|\leqslant C_u(1\wedge|h|)$
and $\int_{\R^d}(1\wedge|h|^2)\nu(\dd h)<\infty$, the stopped
jump martingale is square integrable.
By the stopped It\^o formula, we have
\begin{align*}
\E u(\tau_R,Z_{t,\tau_R})
&=u(t,z)+\E\int_t^{\tau_R}
 [\p_su+\mathscr L^{b,\kappa}_su](s,Z_{t,s})\dd s\\
&\geqslant u(t,z)-\E\int_t^{\tau_R}f(s,Z_{t,s})\dd s,
\end{align*}
where we have used that $\sup_{s\leqslant T,|z|\leqslant R}|\mathscr L^{b,\kappa}_su(s,z)|<\infty$.
Consequently,
$$
u(t,z)\leqslant\E u(\tau_R,Z_{t,\tau_R})
   +C_T\|f\|_{L^p((t,T)\times\R^{2d})}.
$$
Since each path is bounded on $[t,T]$, we have $\tau_R=T$
for all sufficiently large $R$, almost surely.
Letting $R\to\infty$, by the boundedness of $u$ and the terminal condition, we conclude
$$
u(t,z)\leqslant C_T\|f\|_{L^p((t,T)\times\R^{2d})}
\leqslant C_T\|f\|_{L^p((0,T)\times\R^{2d})}.
$$
Taking the positive part and then the supremum over $(t,z)$, we complete the proof.
\end{proof}

We conclude with an application of Corollary~\ref{cor:abp} to a
fully nonlinear kinetic equation. 
Fix  $0<\lambda\leqslant\Lambda<\infty$. For $g\in C_b^2(\R^{2d})$, define
\begin{align}\label{eq:angular-extremal}
\mathcal M_\Sigma^+g(z)
& :=\sup_c\int_{\R^d}\delta^{(2)}_{\Gamma_0h}g(z)
                                  c(\widehat h)\nu(\dd h).
\end{align}
where the supremum is taken over all even Borel functions $c:\mathbb S^{d-1}\to[\lambda,\Lambda]$. 
By \eqref{SW1}, we can write
\begin{align*}
\mathcal M_\Sigma^+g(z)
&
=\sup_c\int_{\mathbb S^{d-1}}c(\theta)\mathcal L_0^\theta g(z)
                                      \,\Sigma(\dd\theta)
=\int_{\mathbb S^{d-1}}[\Lambda(\mathcal L_0^\theta g(z))^+-\lambda(\mathcal L_0^\theta g(z))^-]
                                      \,\Sigma(\dd\theta),
\end{align*}
where $a^\pm:=\max\{\pm a,0\}$ and the supremum is attained by taking
\[
 c(z,\theta):=\lambda+(\Lambda-\lambda)
                 \1_{\{\mathcal L_0^\theta g(z)\geqslant0\}}.
\]
\begin{corollary}\label{cor:abp-extremal}
Let $p$ be as in Theorem~\ref{main:krylov} with $M_\kappa=0$ and
$\beta=\alpha/2$. Let $T>0$ and $0\leqslant f\in L^p((0,T)\times\R^{2d})$.
Suppose that $u\in C_b^{1,2}([0,T]\times\R^{2d})$ satisfies
$u(T,\cdot)=0$ and
\[
 \p_tu+v\cdot\nabla_xu+\mathcal M_\Sigma^+u
    +\1_{\alpha\in[1,2)}M_b|\nabla_vu|\geqslant-f
 \quad\mbox{a.e.\ on }(0,T)\times\R^{2d}.
\]
Then there is a constant $C_T=C(T,p,\Theta)$ such that
\[
 \|u^+\|_{L^\infty((0,T)\times\R^{2d})}
 \leqslant C_T\|f\|_{L^p((0,T)\times\R^{2d})}.
\]
\end{corollary}
\begin{proof}
For $0\leqslant t\leqslant T$ and $\theta\in\mathbb S^{d-1}$, define
\[
 c_t(z,\theta):=\lambda+(\Lambda-\lambda)
                 \1_{\{\mathcal L_0^\theta u(t,z)\geqslant0\}}.
\]
Clearly, $c_t(z,\theta)$ is jointly Borel measurable and even in $\theta$.
Put $\kappa_t(z,h)=c_t(z,\widehat h)$
and
\[
 b_t(z):=
 \begin{cases}
 M_b\dfrac{\nabla_vu(t,z)}{|\nabla_vu(t,z)|},
   &\alpha\in[1,2),\quad \nabla_vu(t,z)\ne0,\\[6pt]
 0,&\text{otherwise}.
 \end{cases}
\]
From the construction, one sees that for $t\in(0,T)$,
\[
 \mathscr L^{b,\kappa}_t u(t,z)
 =v\cdot\nabla_xu(t,z)+\mathcal M_\Sigma^+u(t,z)
     +\1_{\alpha\in[1,2)}M_b|\nabla_vu(t,z)|.
\]
Thus $\p_tu+\mathscr L^{b,\kappa}_t u\geqslant-f$ almost everywhere.
The assertion follows from Corollary~\ref{cor:abp}.
\end{proof}

{\bf Acknowledgements.} This work is supported by the NNSF of China (No. 12595282, 12601259)
and the National Key R\&D Program of China (No. 2023YFA1010103). 

{\bf Statement on AI use.}
ChatGPT (OpenAI) suggested the key idea for adapting the argument
of \cite{HZ26} to the pure-jump setting in Theorem~\ref{main:krylov}
and produced a preliminary draft for a special case.
We subsequently worked through and verified the
mathematical arguments and rewrote the proofs in that earlier draft.
Codex (OpenAI) assisted with the literature search and manuscript
revision, and with developing, drafting and checking the proofs.
We take full responsibility for the content of this paper.

\end{document}